\documentclass[12pt]{amsart}
\usepackage{amssymb}
\usepackage[margin=1in]{geometry}
\usepackage{amsthm}   							
\usepackage{mathtools}		

\usepackage[english]{babel}

\makeatletter
\@namedef{subjclassname@2020}{\textup{2020} Mathematics Subject Classification}
\makeatother

\newtheorem{theorem}{Theorem}[section]
\newtheorem{corollary}[theorem]{Corollary}
\newtheorem{lemma}[theorem]{Lemma}
\newtheorem{proposition}[theorem]{Proposition}

\theoremstyle{definition}
\newtheorem{definition}[theorem]{Definition}
\newtheorem{remark}[theorem]{Remark}
\newtheorem{example}[theorem]{Example}
\newtheorem{problem}[theorem]{Problem}

\numberwithin{equation}{section}

\usepackage[dvipsnames]{xcolor}

\newcommand{\dif}{\mathop{}\!\mathrm{d}}
\DeclareMathOperator{\supp}{supp}

\newcommand{\Dh}{\hat{\Delta}}

\newcommand{\Z}{\mathbb{Z}}

\newcommand{\R}{\mathbb{R}}
\newcommand{\C}{\mathbb{C}}

\newcommand{\TT}{\mathbb{T}}

\newcommand{\Om}{\Omega}
\newcommand{\Op}{\Omega_{+}}
\newcommand{\On}{\Omega_{-}}

\newcommand{\MT}{\mathcal{T}}
\newcommand{\MF}{\mathcal{F}}

\newcommand{\MD}{\mathcal{D}}

\renewcommand{\hat}{\widehat}

\newcommand{\I}{\mathrm{i}}
\newcommand{\e}{\mathrm{e}}

\newcommand{\eps}{\varepsilon}
\newcommand{\vphi}{\varphi}

\DeclarePairedDelimiter\abs{\lvert}{\rvert}		% Gebruik \abs[\big]{...} etc. voor andere groottes.
\DeclarePairedDelimiter\norm{\lVert}{\rVert}

\title[Duality for the Tur\'{a}n problem on LCA groups]{Duality for the Tur\'{a}n problem on \\ locally compact abelian groups}

\author[F. Broucke]{Frederik Broucke}
\thanks{F. Broucke was supported by an Alfr\'ed R\'enyi postdoctoral fellowship, the Hungarian National Research, Development and Innovation Office, grant \# K 147153, and the Austrian Science Fund (FWF) via the project  \#\ 10.55776/ESP4832125.}
\address{Institute of Analysis and Number Theory, TU Graz, Austria}
\email{frederik.broucke@tugraz.at}

\author[Sz. Gy. R\'ev\'esz]{Szil\'ard Gy. R\'ev\'esz}
\thanks{Sz. Gy. R\'ev\'esz was supported by the Hungarian National Research, Development and Innovation Office, grant \#s\ K 147153 and Excellence-151341}
\address{Alfr\'ed R\'enyi Institute of Mathematics\\ Re\'altanoda utca 13--15\\1053 Budapest\\ Hungary}
\email{revesz.szilard@renyi.hu}


\begin{document}

\begin{abstract}
We discuss the Tur\'an extremal problem, which asks for the maximum of the Haar integral of a positive definite function $f$ normalized to $f(0)=1$ and vanishing outside a given open set $\Om$ in an LCA (locally compact Abelian) group $G$. We propose the use of the symmetrized Wiener amalgam space $SW$ for the posing of the extremal question, and perceive the problem as an LP (linear programming) primal problem. We establish the corresponding dual LP problem, formulated for mild distributions, and prove that strong duality holds, that is, the values of the primal and dual problems are equal. This extends work of Gabardo, Kolountzakis--Lev--Matolcsi and Berdysheva--Farkas--Ga\'al--R\'ev\'esz--Ramabulana to the general LCA group setting. Furthermore, our duality results are completely free of extra topological conditions on the set $\Om$. We also show that a dual extremizer exists.
\end{abstract}

\maketitle

\section{Introduction}

Let $G$ be a locally compact abelian (LCA) group with Haar measure $\dif m$, and $\Omega$ an open neighborhood of the neutral element $0$ which is centrally symmetric ($-\Omega=\Omega$).
The main focus of this paper is the \emph{Tur\'an problem} for $\Omega$, which concerns determining the number
\[
	\MT(\Omega) \coloneqq \sup\biggl\{\int_G f\dif m: f \in C(G, \R)\cap L^1(G, \R), \quad f(0)=1, \quad f = 0 \text{ on } G\setminus \Omega,  \quad f \gg 0  \biggr\},
\]
where $f\gg0$ means that $f$ is positive definite. This number can be infinite if $\Omega$ is not of finite measure; otherwise $\MT(\Omega) \le m(\Omega)$ since $\abs{f} \le f(0) \le 1$ whenever $f$ is positive definite.

This extremal problem was first considered by Siegel in a marvelous attempt to improve upon the Minkowski lattice point theorem for ellipsoids \cite{Siegel}. For a nice discussion of the original German paper see \cite{Ramabulana-thesis}. Tur\'an asked the similar question about symmetric intervals $\Omega \coloneqq (-h,h)$ in the torus $\TT \coloneqq \R/\Z$ much later. Based on this question, the extremal problem was attributed to Tur\'an by Stechkin \cite{Stechkin}, and then this name became widespread in the literature. On the torus $\TT$ and for a symmetric interval the exact value was described by Ivanov and his school, see \cite{Ivanov:all_h,IDG,Ivanov-Zametki}. For results in higher dimensions we mention \cite{AB-Turan,Koluntzakis-Revesz,KR-JLond}, where groups were already considered, too. For the history of the problem up until some 15 years ago see \cite{RevTuran}. Further applications are discussed in \cite{AB-paper} and \cite{Ramabulana-thesis}.

The determination of $\MT(\Omega)$ can be considered an infinite dimensional linear programming (LP) problem: one aims to maximize a linear goal function over a set in a vector space defined by a family of linear inequalities. In the finite-dimensional setting, to each so-called \emph{primal} LP corresponds a \emph{dual} LP defined over the dual space. An easy consequence of the definition is that the value of the dual problem is an upper bound for the value of the primal problem, and it is a standard result in finite-dimensional linear programming that one actually has equality here (whenever the problems have finite values, and therefore an extremal vector in the closed range of admissible values).

In the infinite-dimensional setting, the situation is more complicated. First of all, it is often not clear how to formulate the dual problem. Second, once a dual problem has been formulated, an inequality between the values of the primal and dual problem, so-called \emph{weak duality}, is usually straightforward to establish. On the other hand, the \emph{equality} of these values, so-called \emph{strong duality}, is much harder to show and in fact fails in many situations. This is expressed equivalently as ``there can be a duality gap", meaning a strict inequality between the primal and dual values.

Our main result is the formulation of a dual LP problem for the Tur\'an problem and a corresponding \emph{strong duality theorem}.

\medskip

In the last couple of years, there has been substantial developments regarding duality results for the Tur\'an problem (and also its generalizations, so-called (generalized) Delsarte-type problems). We mention specifically the preprints \cite{AB-paper} and \cite{KLM25}, where strong duality was established in the setting of \emph{compact} abelian groups and the Euclidian space $\R^d$ respectively. Both papers require some extra topological or geometrical conditions on the set $\Om$. In this paper, we formulate a dual problem for the Tur\'an problem and prove strong duality in full generality for locally compact abelian groups, without requiring extra conditions on $\Om$.

\medskip

In \cite{AB-paper}, the dual problem is defined over the space of Radon measures on $G$, while in \cite{KLM25} it is defined over the space of tempered distributions. When the group $G$ is not compact, it seems necessary to consider more general objects than measures. Indeed, even for the basic case of the open unit ball in $\R^d$, an extremizer in the dual problem was constructed by Gabardo \cite{Gabardo} and shown not to be a measure.

In our solution, we consider a function space $SW(G)$ whose dual $SW'(G)$ is a subspace of the so-called space of mild distributions $S_0'(G)$ (where here $S_0(G)$ is the Feichtinger algebra on $G$). While these objects are more general than measures, they are not as wild as tempered distributions and can be understood in terms of measures on $G$ and the dual group $\hat{G}$. Finally, the dual problem involves the notion of \emph{strongly vanishing} on an open set $\Om$, which is a slightly stronger notion than being supported in $G\setminus \Om$. For a detailed description of all these notions we refer to Section \ref{sec: preliminaries}.

We formulate two variants of our dual problem. The first is a more classical formulation of a dual problem, while the second is a multiplicative reformulation as in e.g.\ \cite{KLM25}. We set
\begin{align}\label{Tprimedef}
	\MT^{\ast}(\Om)	&\coloneqq \inf \bigl\{s \in\R : -\dif m +s \delta_0 = \nu - \tau \text{ with } \nu, \tau \in SW'(G),\, \nu \gg 0,\, \tau \text{ s.v.\ on } \Om \bigr\}, \\
	\MT'(\Om) 			&\coloneqq \sup\bigl\{\hat{\nu}(\{0\}): \nu \in SW'(G),\, \nu\gg 0,\, \nu = \delta_0 + \tau \text{ with } \tau \text{ s.v.\ on } \Om\bigr\}, \label{T*}
\end{align}
where s.v. stands for strongly vanishing.

For both formulations strong duality holds:
\[
	\MT^{\ast}(\Om) = \MT(\Om) \quad \text{and} \quad \MT(\Om)\MT'(\Om) = 1,
\]
the latter provided that $\MT(\Om) < \infty$.

For the Tur\'an extremal problem, strong duality results were proved for finite groups by Matolcsi and Ruzsa \cite{MatolcsiRuzsa}. The discrete group case was covered by \cite{R-Austral} and \cite{virosztek}. Gabardo \cite{Gabardo} obtained the strong duality result for the unit ball of $\R^d$, and then Kolountzakis, Lev and Matolcsi \cite{KLM25} for sets $\Omega$ in $\R^d$ satisfying their so-called continuous boundary condition. For \emph{compact} $G$, a more general result is given in the recent preprint \cite{AB-paper} for sets satisfying the so-called Assumption O.

\subsection{Linear programming}\label{sec.LP}
Let us give a bit more generalities about linear programming and how the Tur\'an problem fits into this framework.
The abstract formulation of a linear program requires real vector spaces $X$ and $Y$, a notion of nonnegativity in both spaces, i.e., cones $Q\subset X$ and $P\subset Y$, a linear goal function $c: X \to \R$, a linear operator $A: X \to Y$, and a constant vector $b\in Y$. Given these data, the ``primal'' LP problem is to find\footnote{In the literature on infinite dimensional linear programming, the primal program is typically defined as an infimum, and the dual program as a supremum. Both formulations are of course equivalent; considering supremum in the primal program makes more sense in the context of Tur\'an's problem.}
\[
	u \coloneqq \sup \left\{\langle c , x \rangle :x \in X,\,  x\ge_Q 0, \, Ax \ge_P b  \right\}.
\]
(When $C$ is a cone in a vector space, we write $x \ge_C y$ and $y \le_C x$ to mean $x-y \in C$.)
To this primal linear program corresponds the dual linear program
\[
	v \coloneqq \inf \left\{ \langle w , b \rangle : w \in Y',\, A^{\ast} w \ge_{Q^{\ast}} c,\, w \le_{P^{\ast}} 0  \right\},
\]
where $A^{\ast}: Y' \to X': w \mapsto w \circ A$ is the transpose of $A$, and $Q^{\ast}$ and $P^{\ast}$ are the dual cones of $Q$ and $P$, respectively, that is, $Q^{\ast} = \{w \in X': \langle w, x\rangle \ge 0\, \forall x \in Q\}$ and similarly for $P^{\ast}$. If $x \in X$ and $w\in Y'$ are admissible, then
\[
	\langle c, x \rangle \le \langle A^{\ast}w, x \rangle = \langle w, Ax \rangle \le \langle w, b \rangle,
\]
and so $u\le v$. This inequality is called \emph{weak duality}. \emph{Strong duality} is the statement that $u=v$. If $X$ and $Y$ are finite-dimensional (and $u$ and $v$ are finite), then this always holds, but for infinite dimensional spaces this fails in many cases.

\medskip

Clearly it is possible to formulate the Tur\'an problem as an LP (i.e., to define $X$, $Y$, $Q$, $P$, $c$, and $b$ so that $\MT(\Om) = u$). However, there are many choices for the involved spaces and cones, and it is not at all obvious which choices are preferred. The main goal is to find a formulation for which the dual program is feasible (i.e., there are admissible vectors $w$), admits a reasonably concrete interpretation, and for which furthermore strong duality holds.

A natural choice is to take $X$ some function space on $G$ like $C(G)\cap L^1(G)$, $c \coloneqq \int_G$, i.e., the linear functional defined by the Haar measure $\dif m_G$, $A \coloneqq \mathcal F$ the Fourier transform, $Y$ some function space on $\widehat{G}$, -- into which the Fourier transform maps $C(G)\cap L^1(G)$, so that positive definiteness translates to ${\mathcal F}(f) \ge 0$ on $\widehat{G}$. The normalization $f(0)=1$ can be encoded with $f(0) \le 1$: if a nonzero positive definite $f$ satisfies $f(0) \le 1$, then we can consider a positive rescaling (as also $f(0)>0$) so that $f(0)=1$ and the goal functional $\int_G f$ only increases with this rescaling. The condition that admissible functions should vanish outside $\Om$ can be encoded by a cone $Q$ on $X$.

However, such an a priori natural setup often leads to difficulties. For instance, assuming for simplicity that $\Om$ is relatively compact, we can choose $X$ to be $C_c(G)$ equipped with the norm $\norm{\cdot}_{\infty} + \norm{\cdot}_1$ and $Y = C_0(\hat{G})\times \R$ equipped with the norm $\norm{(g,s)} = \norm{g}_{\infty} + \abs{s}$. Next, we take $Q$ to be the cone (in fact subspace) of functions vanishing outside $\Om$, and $P$ the cone of elements $(g,s)$ with $g\ge0$ and $s\ge0$. The linear mapping $A$ is defined as $A:f \mapsto (\hat{f}, -f(0))$, and finally $\langle c,f\rangle = \int_G f\dif m$ and $b = (0,-1)$. It is easily verified that the primal problem corresponds to $\MT(\Om)$ with this setup. The LP dual problem becomes\footnote{Here and elsewhere later we use the standard notation $M(\hat{G})$ for the space of Borel measures on $\hat{G}$ with finite total variation so that $M(\hat{G})$ is the topological dual space of $C_0(\hat{G})$.}
\[
	\inf\bigl\{ s: (\nu, s) \in M(\hat{G})\times \R,\, \nu \ge 0,\, s \ge 0,\, -\hat{\nu} + s\delta_0 - \dif m \text{ supported on } G \setminus \Om\bigr\}.
\]
However, if $\nu$ is a positive measure, then $\hat{\nu}$ is a continuous function which is nonnegative in a neighborhood of the origin, so $-\hat{\nu} + s\delta_0 - \dif m$ can never be supported on $G\setminus \Om$ if $G$ is not discrete. Hence the dual problem is not feasible!

Of course, many variations of the above setup are possible. However, choosing more specialized function spaces can complicate the description of the dual spaces, the adjoint operator can become difficult to handle, etc. These kinds of setups often lead to difficulties in general non-compact LCA groups, so much so that a feasible dual problem (let alone a strong duality theorem) seems not achievable along these lines. So, we will follow a somewhat different approach, in that our operator \emph{will not be} the Fourier transform, and we will treat positive definiteness ``directly'' in the space $X$. For more details explaining the reasons of choosing this approach see \cite{C-paper}, which we follow in this regard.

Specifically, we choose $X$ to be the space of even, real-valued functions in $SW(G)$, $Y=\R$ with the usual ordering (corresponding to the cone $[0,\infty)$), and $C = \{f\in X: f = 0 \text{ on } G\setminus\Om \text{ and } f \gg 0\}$. Next we let $A: f \mapsto -f(0)$, $c = \int_G$, and $b=-1$. We will show that indeed
\[
	\MT(\Om) = \sup\bigl\{\langle c, f\rangle: f\in X,\, f \ge_C 0,\, Af \ge b\bigr\}.
\]
The dual program is
\[
	\inf\bigl\{s: s\in \R,\, s \ge 0,\, s\delta_0 - \dif m \in C^{\ast}\bigr\}.
\]
The crux of the paper is showing that this dual program indeed corresponds to the quantities $\MT^{\ast}(\Om)$ and $\MT'(\Om)$ and that strong duality holds.

\medskip

Different authors treat various settings for the Tur\'an problem, as well as related Delsarte-type problems, mostly taking the liberty to consider different function spaces for $X$. The most used spaces in $\R^d$ are Schwartz functions \cite{cohn:packings,Cohn-Laat-Salmon}, functions of sufficient decay with sufficient decay of their Fourier transform \cite{Gorbachev, Viazovska}, band-limited functions \cite{gorbachev:ball}, or $C(G) \cap L^1(G)$, for general groups. The arising Delsarte-type extremal problems admit equal extremal constants (i.e., the value of the extremal problem is largely independent of the choice of space), although this is not obvious, and requires some conditions \cite{Berdysheva}. This furnishes some flexibility in choosing the space $X$ -- we took the liberty to pick a suitable space between $C(G)\cap L^1(G)$ and the space of, say, Schwartz functions, knowing that the extremal problems have the same values for all these function space choices.

\subsection{Some further background and history on Tur\'an and Delsarte-type problems}
Results on strong duality for such extremal problems on positive definite functions started to surface with number theoretical motivations. The case of infinite discrete Abelian groups were settled essentially in the series of papers \cite{Ruzsa1981, R-Austral, virosztek}.% \cite{R-Austral}, \cite{virosztek}.

The case of some compact LCA groups (more precisely, compact homogeneous spaces) was successfully dealt with first by Arestov and Babenko \cite{AB}. Recently the approach was extended to much more general settings, even to Gelfand pairs and almost arbitrary $\Omega$, (even arbitrary $\Op$ and $\On$, prescribing $f\le 0$ outside $\Op$ and $f\ge 0$ outside $\On$), but only at the expense of the compactness condition and an extra topological condition on $\Om$ \cite{AB-paper}. The compactness assumption is somewhat hidden, but is rather essential in the Arestov--Babenko approach, where the main goal is the estimation of the so-called \emph{kissing numbers}, so that a version of the Delsarte extremal problem is posed on the unit sphere of $\R^d$, which is compact.

Without discreteness or compactness, cracking the duality description of the Delsarte problem and proving strong duality was much harder, and took about two decades from its formulation in \cite{cohn:packings}. We refer the reader to the recent works \cite{Cohn-Laat-Salmon,KLM25,C-paper}, where the solution was presented in increasing generality. The last paper was able to leave the Euclidean structure of $\R^d$ and to address LCA groups in general. Our approach here draws from this one, with a further idea of symmetrizing the function space choice between $G$ and $\widehat{G}$.

Establishing a proper setting of the Delsarte problem with a feasible dual problem and proving strong duality constitute only recent advances. The Tur\'an problem was found even more intricate, so that even in $\R^d$ only a few results are known. Gabardo in one of his last papers \cite{Gabardo} described the dual of the Tur\'an problem for $\Omega$ being the unit ball of $\R^d$, and found an extremal function for $\MT(\Omega)$ and an extremal dual distribution, too. The paper was very important because it demonstrated that, unlike in the Delsarte case, we cannot avoid distributions in the dual problem: already for the possibly nicest set, the unit ball of $\R^d$, Gabardo proved that the extremal distribution is \emph{not} a measure. As we will see, this causes additional difficulties for the Tur\'an problem. To preview the reasons, we encounter that for measures there is no difference between vanishing and strongly vanishing, as defined in Definition \ref{vanishing}, whereas for distributions the two notions split.

\subsection{Existence of extremizers for the primal and dual Tur\'an problems.} Note that the \emph{existence} of an extremal function in $C(G)\cap L^1(G)$ is clarified, under some mild conditions, in \cite{ExpoMath}. We can in fact have this result by a still lighter condition, too. Namely, the condition called ``Assumption O'', introduced in \cite{ExpoMath}, postulates only that in any neighbourhood $U$ of an arbitrary point $x$ of $\partial \Omega$, we have $m_G(U \setminus \Omega)>0$. The reader may check that, first, the earlier condition of ``boundary coherence'' from \cite{ExpoMath} implies Assumption O, whereas boundary coherence is implied by the ``continuous boundary'' condition of \cite{KLM25}, and, second, that the proof of the existence of an extremizer in \cite{ExpoMath} goes through even with the lighter Assumption O. See the end of Section \ref{sec:Main proof} and the beginning of Section \ref{sec:maximizers} for more on these. In Section \ref{sec:maximizers}, we will comment further on the existence of maximizers for the primal problem and also discuss the existence of extremizers of the dual problem.

\subsection{Structure of the paper.} After this Introduction we summarize in Section \ref{sec: preliminaries} the preliminaries from functional analysis and harmonic analysis, in particular about the Feichtinger algebra and other modulation invariant Segal algebras, and from spectral synthesis. Next, in Section \ref{sec:lemmas} we present some lemmas, some of which were obtained very recently or appear here at the first time. These will be crucial in Section \ref{sec:Main proof} where we prove our main results about duality. In Section \ref{sec:maximizers} we prove that the dual Tur\'an problem always has an extremizer. For the primal problem this is already known, at least under slight conditions. Also we discuss why the conditioning for the existence of the extremizer of the primal Tur\'an problem may be necessary or at least hard to completely remove. In Section \ref{sec:generalized} we discuss some of the generalizations to Delsarte-type problems and their accessibility via our approach here. Finally, in the Appendix we prove by constructing examples that the space $SW(G)$ we work with is strictly larger than the Feichtinger algebra $S_0(G)$, and, conversely, that $S_0'(G)$ -- which will be called the space of \emph{mild distributions} -- contains $SW'(G)$ strictly. In fact, we also give an explicit description of elements of the topological dual space $SW'(G)$ in Proposition \ref{p:SWprime}.

\section{Preliminaries}
\label{sec: preliminaries}

\subsection{Normalization of the Haar measure and Fourier transform}
The Haar measure on $G$ is uniquely determined up to a multiplicative constant. We fix a choice of Haar measure $\dif m = \dif m_G$, and with this choice define the Fourier transform of a function $f \in L^1(G)$ as
\[
	\hat{f}: \hat{G} \to \C: \chi \mapsto \hat{f}(\chi) = \int_G f(x)\overline{\langle \chi, x\rangle}\dif m_G(x).
\]
Occasionally the notation $\MF(f)$ will also be used for the Fourier transform.

Having fixed the Haar measure on $G$, we normalize the Haar measure on the dual group $\dif m_{\hat{G}}$ such that
\begin{equation}
\label{normalization dual measure}
	f(x) = \int_{\hat{G}} \hat{f}(\chi) \langle \chi, x\rangle \dif m_{\hat{G}}(\chi),
\end{equation}
whenever $f \in L^1(G)$ is such that $\hat{f} \in L^1(\hat{G})$. For example, for $G=\R^d$ and normalizing $\dif m_G$ to be the Lebesgue measure, the corresponding Haar measure on $\hat{G} \cong \R^d$ is $(2\pi)^{-d}$ times the Lebesgue measure. If $G$ is a finite group and $\dif m_G$ the counting measure, then $\dif m_{\hat{G}}$ is $(\#G)^{-1}$ times the counting measure on $\hat{G}$.

We also note that $\hat{f\ast g} = \hat{f}\hat{g}$ for $f, g \in L^1(G)$ and that, with the normalization \eqref{normalization dual measure}, $\hat{fg} = \hat{f}\ast\hat{g}$ if additionally $fg \in L^1(G)$ and $\hat{f}, \hat{g} \in L^1(\hat{G})$.

\subsection{Segal algebras and the Feichtinger algebra}
Given a locally compact abelian group $G$, a Segal algebra $S$ over $G$ is a subspace of $L^1(G)$ which satisfies the following properties:
\begin{enumerate}
	\item $S$ is dense in $L^1(G)$;
	\item $S$ is equipped with a norm $\norm{\cdot}_S$ which makes it a Banach space that is continuously embedded in $L^1(G)$;
	\item denoting translation by $x\in G$ by $T_x$: $T_x f(y) \coloneqq f(y-x)$, we have that $S$ is closed under translations and satisfies $\norm{T_x f}_S = \norm{f}_S$ for every $x\in G$ and $f\in S$;
	\item for a fixed $f\in S$, the map $G\to S: x\mapsto T_x f$ is continuous.
\end{enumerate}
It can be shown that any Segal algebra $S$ is closed under convolution and is a Banach algebra. We refer to \cite{Re71} for more background on Segal algebras.

A fundamental example of a Segal algebra is the \emph{Feichtinger algebra} $S_0(G)$. One way to define it is
\[
	S_0(G) \coloneqq \biggl\{f \in L^1(G): \int_{\hat{G}} \norm{(\gamma f)\ast g}_1 \dif m(\gamma) < \infty\biggr\},
\]
equipped with the norm $\norm{f}_{S_0} \coloneqq \int_{\hat{G}} \norm{(\gamma f) \ast g}_1 \dif m(\gamma)$ for a given fixed $g\in L^1(G)\setminus \{0\}$. One can verify that this definition of $S_0(G)$ does not depend on the choice of the non-zero $g$ and that different choices lead to equivalent norms. The Feichtinger algebra has many nice properties. First of all it is Fourier invariant, meaning that $\mathcal{F}(S_0(G)) = S_0(\hat{G})$. Also it satisfies a certain minimality property: if $S$ is a Segal algebra which is \emph{closed under modulation by characters} and whose norm is invariant under modulation\footnote{$S_0(G)$ clearly satisfies this property.}, then $S_0(G)$ embeds continuously in $S$. Another property which will be often used throughout this paper is that $C_c(G) \cap A(G) \subseteq S_0(G)$, i.e., compactly supported continuous functions with integrable Fourier transform belong to the Feichtinger algebra. In particular, if $K\subseteq G$ is compact, its ``triangle function" $\mathbf{1}_K \ast \mathbf{1}_K$ belongs to $S_0(G)$. We refer to \cite{Ja18} for an extensive overview of the Feichtinger algebra and some of its properties, as well as a detailed description of many equivalent norms on $S_0(G)$; another useful reference is \cite{FRSS2024}.

The Feichtinger algebra provides a natural space of test functions on an arbitrary locally compact abelian group $G$, and its topological dual $S_0'(G)$ a natural space of distributions. The elements of the dual are sometimes called \emph{translation-bounded quasimeasures} and sometimes also \emph{mild distributions}. We use the latter terminology in this work. By duality, the Fourier transform defines a homeomorphism
\[
	\mathcal{F}: S_0'(G) \to S_0'(\hat{G}): \nu \mapsto \hat{\nu}, \quad  \langle \hat{\nu}, f\rangle \coloneqq \langle \nu, \hat{f}\rangle,
\]
where $\hat{f}$ denotes the Fourier transform of $f\in S_0(\hat{G})$ upon identification of $\hat{\hat{G}}$ with $G$. Namely,
\[
	\hat{f}: G \to \C: x \mapsto \int_{\hat{G}}f(\chi)\overline{\langle \chi, x\rangle}\dif m_{\hat{G}}(\chi)
\]
(with $\dif m_{\hat{G}}$ normalized such that \eqref{normalization dual measure} holds). In particular\footnote{This is consistent with the original definition of the Fourier transform when these mild distributions correspond to $L^1$-functions. For instance, for $G$ a finite group equipped with the counting measure, the Haar measure corresponds to the constant function ${\mathbf 1}$, whose Fourier transform as $L^1$-function is $\hat{{\mathbf 1}}(\chi) = \# G$ if $\chi$ is the trivial character, and zero else. As $\dif m_{\hat{G}}$ is normalized as $(\#G)^{-1}$ times the counting measure, there holds that
\[
\langle \hat{\dif m_G}, f\rangle = \int_{\hat{G}}f(\chi)\hat{{\mathbf 1}}(\chi)\dif m_{\hat{G}}(\chi) = f(0)
\]
for any function $f:\hat{G} \to \C$. }, $\hat{\dif m_G} = \delta_0$ and $\hat{\delta_0} = \dif m_{\hat{G}}$.

Mild distributions generalize \emph{translation-bounded measures}, which are Radon measures $\mu$ on $G$ such that
\[
	\sup_{x\in G}\abs{\mu}(x+K) < \infty
\]
for every compact $K \subseteq G$ and with $\abs{\mu}$ denoting the total variation measure of $\mu$. If $\mu$ is a translation-bounded measure on $G$, it also defines a mild distribution\footnote{However, a mild distribution (translation-bounded quasimeasure) which is also a Radon measure is not necessarily a translation-bounded measure, see \cite{AG-Memoirs}.}. Via the Fourier transform, also translation-bounded measures on $\hat{G}$ define mild distributions on $G$.

Given a mild distribution $\nu$, we define two notions of vanishing of $\nu$ on an open set $U\subseteq G$.
\begin{definition}
\label{vanishing}
The mild distribution $\nu$ \emph{vanishes on $U$} if $\langle \nu, f \rangle = 0$ whenever $f\in S_0(G)$ is such that $\supp f \subseteq U$. If $\langle \nu, f\rangle = 0$ whenever $f\in S_0(G)$ is such that $f(x) = 0$ for $x\in G\setminus U$, we say that \emph{$\nu$ vanishes strongly on $U$}.
\end{definition}

If $\nu$ is a measure, then $\nu$ vanishes on $U$ if and only if $\nu$ vanishes strongly on $U$ if and only if $\abs{\nu}(U)=0$. This is a consequence of inner regularity (on open sets) of Radon measures.

If one defines the support of $\nu$ in the usual way as the complement of the largest open set on which $\nu$ vanishes, then $\nu$ vanishing on an open $U$ is equivalent with $\supp \nu \subseteq G\setminus U$. We point out that a similar notion of ``strong support" is not well-defined: there is not necessarily a largest open set on which a mild distribution strongly vanishes. In fact, it does not necessarily follow that a mild distribution strongly vanishes on the union $\cup_i U_i$ of a family of open sets if it strongly vanishes on each member of the family $U_i$; see the example below.

Clearly, if $\nu$ vanishes strongly on $U$, it also vanishes on $U$. The opposite can however fail. A famous example exhibiting this behavior is due to Schwartz: let $G=\R^3$ and $U= \R^3 \setminus \mathbb{S}^2$. Letting $\nu$ be the radial derivative of the surface measure on $\mathbb{S}^2$ (see also \eqref{derivative surface measure} below), whose Fourier transform is the bounded function (and hence a translation-bounded measure) $\hat{\nu}(\xi) = -\frac{\sin(\norm{\xi})}{\norm{\xi}} + \cos(\norm{\xi})$, one can see that $\nu$ vanishes on $U$, but not strongly.

\subsection{A special space of functions}\label{sec:SWdef} In our work we will use the function space
\[
	SW(G) \coloneqq W(G) \cap \mathcal{F}^{-1}(W(\hat{G})),
\]
a symmetrized version (with respect to Fourier transform) of the Wiener amalgam space $W(G) \coloneqq (C,\ell^1)(G)$. We found the space $SW(G)$ quite natural for dealing with extremal problems on positive definite functions, although we are not aware of the application of it in any previous work on the theme. This space is mentioned in Theorem 4 under point 3 in the recent work \cite{Feichtinger2025} as a particular instance of a Fourier-invariant Segal algebra (and moreover a so-called Banach algebra of test functions).

An essentially equivalent setting for our investigation would be the \emph{Feichtinger algebra} $S_0(G)$, but we will see some advantages of our somewhat different choice.  But one thing we should mention right away: the space $SW$ happens to be a Segal algebra, also invariant under modulation by characters, so that $S_0$ is continuously and densely embedded in $SW$. Therefore, $SW'\subseteq S_0'$, thus providing some control on the dual objects. A precise description of $SW'$ will be given in Proposition \ref{p:SWprime} below. For compact or discrete groups $G$ we trivially have $SW(G) = S_0(G)$, but if $G$ is neither compact nor discrete, then $S_0(G) \subsetneq SW(G)$, as shown by Losert \cite{Losert80} (see also Appendix \ref{SW not S}).
%although this is not immediately obvious. It is also not fully clear from the literature if $S_0 \subsetneq SW$ is already well-known -- to be sure, we give examples of elements of $SW(\R) \setminus S_0(\R)$ and $S'_0(\R)\setminus SW'(\R)$ in the Appendix.

\medskip

For describing our space and a concrete norm on it, we will use\footnote{Another approach is possible via so-called bounded uniform partitions of unity, see e.g.\ \cite{F24} and \cite{FRSS2024}.} a structured tiling of the group $G$ (and also one for its dual $\hat{G}$). By the Structure Theorem of LCA groups, see \cite[Theorem 2.4.1.]{Rudin}, $G$ has an open-closed subgroup $G_0$ such that $G/G_0$ is discrete, and such that $G_0$ is the direct sum of a compact subgroup $H$ and a Euclidean space $\R^d$, $d \ge 0$.

It follows that there is a relatively compact neighborhood of the origin $B$ which \emph{tiles} $G$ with a discrete set $L$: $G = B + L$ and every element $g\in G$ has a unique representation as $g = b + \ell$ with $b\in B$, $\ell\in L$. Namely, we can consider a lattice (discrete subgroup of maximal rank) $L_0$ in $\R^d$ with fundamental domain $V$ which is a neighborhood of the origin in $\R^d$, and then let $B = H + V$, $L = L_0 +R$, where  $R$ is a coset representative set of $G/G_0$.

Note that $0<m_G(B)<\infty$. An important property of this representation for us is that whenever a translate $x+B$ intersects another translate $y+B$, with say $x=b_1+\ell_1+r_1$ and $y=b_2+\ell_2+r_2$, with $b_i\in B$, $\ell_i \in L_0$, $r_i \in R$ ($i=1,2$), then $x-y \in B-B \subseteq G_0$, hence in particular $r_1 = r_2$.

Fix now such a tiling $G = B+L$ and a similar tiling for the dual group $\hat{G} = D+\Lambda$, where again $D$ is a relatively compact neighborhood of the origin and $\Lambda$ is a discrete set which is the sum of a lattice subgroup and a coset representative set of a discrete quotient of $\hat{G}$ by an open-closed subgroup.

The \emph{Wiener amalgam space} $W(G) \coloneqq (C, \ell^1)(G)$ consists of all continuous functions $f: G \to \C$ satisfying
\[
	\sum_{\ell\in L}\sup_{b\in B}\abs{f(b + \ell)} < \infty.
\]
This is a Banach space and in fact a Segal algebra when equipped with the norm $\norm{f}_{W} \coloneqq \sup_{x\in G}\sum_{\ell\in L,}\sup_{b\in B}\abs{f(x+b+\ell)}$. Note that this norm is translation invariant, but depends on the choice of the sets $B$ and $L$. Sometimes, this space is also called the \emph{Wiener algebra} in view of its origin \cite{Wiener}. In \cite{C-paper}, it is denoted by $C^{\infty, 1}(G)$. Its dual is the space of translation-bounded measures on $G$, which we denote by $M_{\infty}(G)$. This duality was proved by several authors independently; for general LCA groups the result is due to Feichtinger \cite{Feichtinger1977}. See also \cite{FournierStewart1985} and the references therein. It is equipped with the translation-invariant norm $\norm{\mu}_{M_{\infty}} = \sup_{x \in G} \abs{\mu}(x+B)$.

\medskip

Next we set $SW(G) = W(G) \cap \MF^{-1}(W(\hat{G}))$; explicitly
\begin{align*}
	SW(G) & \coloneqq \bigl\{f \in C(G) \cap L^1(G): \norm{f}_{W(G)} + \norm{\hat{f}}_{W(\hat{G})} < \infty  \bigr\}.
\end{align*}
We equip it with the norm
\begin{align*}
	\norm{f} 	& \coloneqq \norm{f}_{W(G)} + \norm{\hat{f}}_{W(\hat{G})}\\
			& = \sup_{x\in G}\sum_{\ell\in L}\sup_{b\in B}\abs{f(x+b+\ell)} + \sup_{\gamma\in \hat{G}}\sum_{\lambda\in\Lambda}\sup_{\beta\in D}\abs{\hat{f}(\gamma+\beta+\lambda)}.
\end{align*}
This norm depends on the choices of $B, L, D$ and $\Lambda$, but other choices lead to equivalent norms. Equipped with this norm, $SW$ is a Banach space which is Fourier invariant in the strict sense that $\mathcal{F}(SW(G)) = SW(\hat{G})$ and the Fourier transform is an isometric isomorphism if $SW(\hat{G})$ is equipped with the norm where the roles of $B, L$ and $D, \Lambda$ are reversed.

\begin{proposition}
The Banach space $SW(G)$ is a Segal algebra. Moreover, its norm is also invariant under modulation. Therefore, the Feichtinger algebra $S_0(G)$ is continuously and densely embedded in $SW(G)$.
\end{proposition}

\begin{proof} See \cite[Theorem 4.3]{Feichtinger2025}.
\end{proof}

Because $S_0$ embeds densely into $SW$, the topological dual $SW'$ of $SW$ can be identified with a subspace of mild distributions. We have the following concrete description of the elements of $SW'$.
\begin{proposition}\label{p:SWprime}
A mild distribution $\nu \in S_0'(G)$ belongs to $SW'(G)$ if and only if it can be written as
\[
	\nu = \mu_1 + \hat{\mu_2},
\]
where $\mu_1$ and $\mu_2$ are translation-bounded measures on $G$ and $\hat{G}$ respectively.
\end{proposition}

This decomposition is not unique. Indeed, it is easy to see that once one decomposition of $\nu$ is prescribed by the one above, then all its decompositions are obtained  as
\[
(\mu_1 - \mu) + \MF(\mu_2 + \MF^{-1}\mu),
\]
where $\mu$ runs over the space of translation-bounded measures whose (distributional) Fourier transform is also a translation-bounded
measure\footnote{This space was introduced as the space of transformable measures whose Fourier transform is also transformable in \cite{AG-Memoirs}.
It coincides with the space of translation-bounded and transformable measures as established by Feichtinger in \cite[Th\'eor\`eme C (ii)]{Feichtinger1980}; see also \cite[Section 8]{FRSS2024}}.

\begin{proof}
Clearly every such sum defines an element of $SW'(G)$. Suppose conversely that $\nu \in SW'(G)$. Consider the map
\[
	\alpha: SW(G) \to W(G) \times W(\hat{G}): f \mapsto (f,\hat{f}).
\]

Clearly $\alpha$ is a homeomorphism of $SW(G)$ onto its image $\alpha(SW(G))$, which is a closed subspace of $W(G) \times W(\hat{G})$. The pushforward $\nu_\alpha = \nu\circ\alpha^{-1}$ of $\nu$ under $\alpha$ is a continuous linear form on $\alpha(SW(G))$, which by the Hahn--Banach theorem admits a continuous linear extension $\tilde{\nu}_\alpha$ to the whole space $W(G) \times W(\hat{G})$. The dual of the latter space is canonically isomorphic to the direct sum of their duals, i.e.\ $M_{\infty}(G) \oplus M_{\infty}(\hat{G})$. In particular there exists $\mu_1 \in M_{\infty}(G)$ and $\mu_2 \in M_{\infty}(\hat{G})$ such that $\langle \tilde{\nu}_{\alpha}, (f,g)\rangle = \langle\mu_1, f\rangle + \langle \mu_2, g\rangle$. Hence
\[
	\langle \nu, f\rangle = \langle \mu_1, f\rangle + \langle \mu_2, \hat{f}\rangle = \langle \mu_1 + \hat{\mu_2}, f\rangle, \quad f \in SW(G).
\]
\end{proof}

For the Tur\'an problem it is natural to restrict ourselves to real-valued even functions. Hence we consider the closed subspace
\[
	X(G)\coloneqq \{f\in SW(G): f\text{ real-valued and even}\}.
\]
This is a real Banach space, which is however not a (real) Segal algebra as it is not closed under translation. Note that $\mathcal{F}(X(G)) = X(\hat{G})$ and that the Fourier transform and inverse Fourier transform coincide on $X(\hat{G})$.

The dual $X'$ of $X$ can be identified with the real even elements of $SW'$:
\[
	X' = \bigl\{\nu \in SW': \langle \nu, f\rangle \in \R \text{ whenever $f$ is real-valued and } \langle \nu, f\rangle = 0 \text{ whenever $f$ is odd}\bigr\}.
\]

\subsection{Spectral synthesis}
\label{subsec: spectral}
An important role will be played by the notion of \emph{spectral synthesis}. Let $A\subseteq G$ be a closed set and assume for simplicity that it is centrally symmetric. We recall that $A$ is of spectral synthesis if the following property holds: if $I$ is a closed ideal of $L^1(\hat{G})$ such that
\[
	A = Z(I) \coloneqq \bigcap_{g\in I}\bigl\{x\in G: \hat{g}(x)=0\bigr\},
\]
then
\[
	I = \bigl\{g\in L^1(\hat{G}): \forall x \in A: \hat{g}(x) = 0\bigr\},
\]
i.e., there is only one closed ideal which has zero-set $A$.

Equivalently, $A$ is of spectral synthesis when there is a unique translation-invariant weak-$\ast$ closed subspace $\Phi$ of $L^\infty(\hat{G})$ whose spectrum equals $A$. Here the spectrum $\sigma(\Phi)$ of $\Phi$ is defined as the set of continuous characters contained in $\Phi$: $\sigma(\Phi) = \Phi \cap G$, where we identify $G\cong \hat{\hat{G}}$.

Finally, the most important equivalence for us is that $A$ is of spectral synthesis if and only if every $g \in L^1(\hat{G})$ for which $\hat{g}$ vanishes on $A$ can be approximated in $L^1(\hat{G})$ by functions $h\in L^1(\hat{G})$ for which $\hat{h}$ vanishes on an open set containing $A$.

It is known that if $A$ is such that its boundary $\partial A$ contains no perfect set, then $A$ is of spectral synthesis. Also in $\R^d$, polyhedral sets and star-shaped bodies are of spectral synthesis. It was famously shown by Malliavin that every non-discrete LCA group contains closed sets which are not of spectral synthesis. We refer to \cite[Chapter 7]{Rudin} for more details on the notion of spectral synthesis.

\medskip

Given a Segal algebra $S$ over $G$, its closed ideals are in one-to-one correspondence with the closed ideals of $L^1(G)$. Namely, every closed ideal $I_S$ of $S$ is given by $I_S = I \cap S$ for a unique closed ideal of $L^1(G)$; $I$ is the closure of $I_S$ in $L^1(G)$. For a proof of this fact, we refer to \cite[Theorem 9.1]{Re71}. As a consequence, the notion of spectral synthesis for a Segal algebra is equivalent with that of $L^1$: if $S$ is a Segal algebra over $\hat{G}$, in the above equivalent definitions of spectral synthesis we may everywhere replace $L^1(\hat{G})$ by $S$ and $L^\infty(\hat{G})$ by $S'$.

Finally, we connect spectral synthesis with the notion of strongly vanishing.
\begin{proposition}
Let $U\subseteq G$ be an open set and $A = G\setminus U$. %Then 
$A$ is a set of spectral synthesis if and only if every mild distribution $\nu$ vanishing on $U$ also strongly vanishes on $U$.
\end{proposition}
\begin{proof}
If $A$ is of spectral synthesis and $f\in S_0(G)$ vanishes on $A$, then according to the above we can write $f$ as the limit in $S_0(G)$ of functions $f_n$ with $\supp f_n \subseteq U$. It follows that every mild distribution which vanishes on $U$ also strongly vanishes on $U$.

Conversely, suppose that every mild distribution which vanishes on $U$ also strongly vanishes on $U$ and let $I$ be a closed ideal in $S_0(\hat{G})$ with $Z(I)=A$. It is a well-known fact that $I$ contains all functions $f \in S_0(\hat{G})$ with $\supp \hat{f} \subseteq U$; see \cite[Cor. 7.2.5(a)]{Rudin} for the $L^1$-case and apply the aforementioned ideal correspondence theorem. Let now $\nu \in S_0'(\hat{G})$ be such that it annihilates $I$, i.e., $\langle \nu, f\rangle = 0$ for every $f\in I$. Then the inverse Fourier transform $\MF^{-1}\nu$ vanishes on $U$, and so also vanishes strongly on $U$ by our assumption. But then it follows that $\langle \nu, f\rangle = 0$ whenever $\hat{f}$ vanishes on $A$. Since this holds for every such $\nu$, the Hanh--Banach theorem implies that $I = \{f\in S_0(\hat{G}): \hat{f} = 0 \text{ on } A\}$.
\end{proof}

\section{Preparatory lemmas}\label{sec:lemmas}

The proof of the main result is a combination of two important lemmas. The first, Lemma \ref{general duality}, is taken from \cite{C-paper} and is a general duality statement which restates the original extremal problem in terms of an extremal problem involving the dual cone. The second crucial lemma, Lemma \ref{Q-P=Y}, will allow us to give an explicit description of that dual cone. Giving this explicit description was in fact the main difficulty in this project; the choice of the function space $SW$ makes this possible.

\begin{lemma}[Lemma 2.3 of \cite{C-paper}]
\label{general duality}
Let $E$ be a real topological vector space with topological dual $E'$, $C\subseteq E$ a convex cone, and $\sigma, \rho \in E'$. Assume that $\sigma$ is strictly positive on $C$, meaning that $\langle \sigma, f \rangle > 0$ for every $f\in C \setminus\{0\}$. Then
\[
	\inf\bigl\{\langle\rho, f \rangle: f\in C,\, \langle \sigma, f \rangle = 1\bigr\} = \sup\bigl\{s\in \R: \rho - s\sigma \in C^{\ast}\bigr\}.
\]
Here, $C^{\ast} \coloneqq \bigl\{\tau \in E': \langle \tau, f \rangle \ge 0\, \forall f \in C\bigr\}$ denotes the dual cone of $C$.
\end{lemma}

In the space $X$, we consider the following sets:
\begin{align*}
	Q_{\Omega} 	&= \bigl\{f\in X: f(x) = 0 \text{ whenever } x\in G\setminus \Omega\bigr\},\\
	P			&= \bigl\{f \in X: \hat{f} \ge 0 \bigr\},
\end{align*}
so $Q_{\Omega}$ is the closed subspace of functions vanishing outside $\Omega$ and $P$ is the closed cone of positive definite functions.

\bigskip

The following lemma is the key to the duality result. It is inspired by the construction in \cite{C-paper}, however, we transplant it to the dual group $\hat{G}$, i.e., to the Fourier side.
\begin{lemma}
\label{Q-P=Y}
We have $Q_{\Omega} - P = X$.
\end{lemma}
\begin{proof}
Let $V \subseteq G$ be a compact centrally symmetric neighborhood of the origin such that $V + V \subseteq \Omega$ and set $\Delta := \mathbf{1}_V \ast \mathbf{1}_V$, where $\mathbf{1}_V$ denotes the characteristic function of $V$. Clearly $\Delta \in X$ and $\hat{\Delta} \ge 0$. Moreover, $\Delta$ vanishes outside $\Omega$. We will exploit that together with $\Delta$, also multiples of it by any character remain positive definite and vanishing outside $\Omega$, hence also positive linear combinations of such functions are also positive definite and vanish outside $\Omega$.

Next we work on the dual group $\hat{G}$. By continuity of $\Dh$, there exists a compact neighborhood $U \subseteq \hat{G}$ of $0$ such that $\Dh(\gamma) \ge \Dh(0)/2 = m_{G}(V)^2/2$ for $\gamma \in U$.

Recall that the Structure Theorem of LCA groups furnishes an open-closed subgroup $\Gamma \subseteq \hat{G}$ and a tiling $\hat{G} = D + \Sigma$, where $D\subseteq \Gamma$ is a relatively compact neighborhood of the origin, $\Gamma  = D + \Lambda$ for a lattice subgroup $\Lambda \cong \Z^d$, and $\Sigma = \Lambda + \Theta$ with $\Theta$ a discrete set of coset representatives of the quotient $\hat{G}/\Gamma$. By intersecting with $\Gamma$, we may assume that $U\subseteq \Gamma$.

Next, take a finite set $T=\{\tau_1,\ldots,\tau_n\} \subset \Gamma$ with $U+T$ covering $D$ -- such a covering exists, for $U$ is a neighborhood of 0, and $D$ is relatively compact.
If $(U +\sigma+ \tau_k) \cap  (D+\sigma') \ne \varnothing$ with $\sigma, \sigma' \in \Sigma$ and $\tau_k \in T$, then $\sigma-\sigma' \in \Gamma
$, i.e., $\sigma=\lambda+\theta$ and $\sigma'=\lambda'+\theta$ with $\lambda, \lambda' \in \Lambda$ and the same $\theta \in \Theta$, and cancelling leads to $(U+\lambda+\tau_k) \cap (D+\lambda') \ne \varnothing$, so that $\lambda'-\lambda \in U-D+T$, which is relatively compact. Now $\lambda'-\lambda \in \Lambda$ (because $\Lambda$ is a lattice) and by discreteness its intersection with $U-D+T$ is a \emph{finite} subset $\Lambda^{\ast}$ of $\Lambda$, say of size $m$, and therefore $U + \lambda + \tau_k  \subseteq D+ \lambda + \Lambda^{\ast}$ and
\begin{equation}\label{Ucover}
U + \sigma + \tau_k  \subseteq D+ \sigma + \Lambda^{\ast}.
\end{equation}
Let now $f\in X$ be arbitrary. Then $X\subset SW$ entails that $\sum_{\sigma \in \Sigma} \sup_{D+\sigma}\abs{\hat{f}} < \infty$ (and in particular only countably many terms are non-zero). Write
\[
	a_{\sigma, k} \coloneqq \sup_{\gamma\in U}\abs{\hat{f}(\gamma + \sigma + \tau_k)} = \sup_{U+\sigma+\tau_k} \abs{\hat{f}}.
\]
Then using \eqref{Ucover} and the property that $\Lambda+\lambda^{\ast}$ is just $\Lambda$, we find
\begin{align}\label{sum a_lambda,k} \notag
	\sum_{\sigma \in \Sigma} \sum_{k=1}^n a_{\sigma, k}
		& \le \sum_{\sigma \in \Sigma} \sum_{k=1}^n \max_{\lambda^{\ast} \in \Lambda^{\ast}} \sup_{D+\sigma+\lambda^{\ast}} \abs{\hat{f}}
	\le \sum_{k=1}^n  \sum_{\sigma \in \Sigma} \sum_{\lambda^{\ast} \in \Lambda^{\ast}} \sup_{D+\sigma+\lambda^{\ast}} \abs{\hat{f}} \\
		& = n \sum_{\theta \in \Theta} \sum_{\lambda^{\ast} \in \Lambda^{\ast}} \sum_{\lambda' \in \Lambda} \sup_{D+\theta+\lambda'} \abs{\hat{f}} = n m \sum_{\sigma' \in \Sigma}  \sup_{D+\sigma'} \abs{\hat{f}} \le n m \norm{f}_{SW}.
\end{align}
In particular, only countably many $a_{\sigma, k}$ are non-zero.

We set
\[
	q(x) \coloneqq \sum_{\sigma\in\Sigma}\sum_{k=1}^n \frac{2a_{\sigma,k}}{\Dh(0)}\bigl(2+\sigma\tau_k(x) + \overline{\sigma\tau_k}(x)\bigr)\Delta(x).
\]
By \eqref{sum a_lambda,k} this series converges normally in the norm of $SW$ (that is, the norm of its terms form a convergent numerical series), and hence defines an element of $SW$. Clearly $q$ is even, real-valued, and vanishes outside $\Omega$, hence $q \in Q_{\Omega}$ (and moreover $q \ge 0$). Now
\[
	\hat{q}(\gamma) = \sum_{\sigma\in\Sigma}\sum_{k=1}^n \frac{2a_{\sigma, k}}{\Dh(0)}\bigl(2\Dh(\gamma) + \Dh(\gamma-\sigma-\tau_k) + \Dh(\gamma+\sigma+\tau_k)\bigr).
\]
Let $\gamma \in \hat{G}$ be arbitrary. Then for some $\sigma \in \Sigma$ and $k \in \{1,2,\ldots,n\}$ we have $\gamma \in \sigma + \tau_k + U$. But then $\hat{f}(\gamma) \le a_{\sigma,k} \le \frac{2a_{\sigma,k}}{\Dh(0)}\Dh(\gamma-\sigma-\tau_k) \le \hat{q}(\gamma)$.

We conclude that $\hat{q}\ge \hat{f}$ everywhere on $\hat{G}$, that is, $q-f \in P$, which finishes the proof.
\end{proof}

Finally, we also require a dual cone intersection formula due to Jeyakumar and Wolkowicz. Their proof rests on a result concerning subdifferentials of convex functions by Attouch and Brezis \cite[Corollary 2.1]{AB86}, which they apply to the indicator functions of $R$ and $S$.
\begin{lemma}[Lemma 2.2(a) of \cite{JW90}]
\label{J-W}
Let $E$ be a real Banach space. If $R$, $S \subseteq E$ are closed convex sets with $0 \in R\cap S$ and such that the cone generated by $R-S$ is a closed subspace of $E$, then $(R\cap S)^{\ast} = R^{\ast}+S^{\ast}$.
\end{lemma}

It is obvious that $(R\cap S)^{\ast}$ contains $R^{\ast}, S^{\ast}$, hence also their sum, and the weak-$\ast$ closure of the sum as well. If $R$ and $S$ are closed convex cones, then this containement becomes an equality, i.e., $(R\cap S)^{\ast} = \overline{R^{\ast}+S^{\ast}}$, because if we equip $E'$, with the weak-$\ast$ topology then its dual is canonically isomorphic with $E$ itself, and the dual cone of both $(R\cap S)^{\ast}$ and $\overline{R^{\ast}+ S^{\ast}}$ (the closure understood in the weak-${\ast}$ topology of $E'$), or in fact, already of $R^{\ast}+ S^{\ast}$, is just $R\cap S$. Indeed, $((R\cap S)^{\ast})^{\ast}=R\cap S$ as the bidual of any closed convex cone is itself\footnote{More generally, the bidual cone of any set $A$ is the closed convex cone generated by $A$.}. Now $(R^{\ast}+ S^{\ast})^{\ast}$ is certainly a closed cone containing $R \cap S$, moreover, if $x \in (R^{\ast}+ S^{\ast})^{\ast}$, then for all $f \in R^{\ast}$ and $g \in S^{\ast}$ we must have $\langle f, x \rangle \ge 0$ and $\langle g, x\rangle \ge 0$, so that $x \in (R^{\ast})^{\ast}=R$ and likewise $x \in S$, hence $x \in R\cap S$. Hence, $(R\cap S)^{\ast}$ and $\overline{R^{\ast}+S^{\ast}}$ have the same dual cone, and as they are closed convex cones themselves, they are equal.

In our application, handling the weak-${\ast}$ closure is difficult. The advantage of the Jeyakumar--Wolkowicz lemma is that under suitable conditions we can avoid considering this closure, as $R^{\ast}+S^{\ast}$ is already weak-$\ast$ closed. There is a well-known result furnishing this property under the assumption that the interior of one of the cones intersects the other cone. However, cones of positive definite functions have empty interior. The same way, the sign conditions of our extremal problem define a cone with empty interior: in any neighborhood of a function vanishing somewhere there can be one not vanishing. So for extremal problems on positive definite functions with sign restrictions the standard result is not applicable. The approach through this lesser known Jeyakumar--Wolkowicz lemma to extremal problems on positive definite functions was introduced in \cite{Zeitschrift}.

In fact, we will need a special case of the above result and from the papers of Jeyakumar and Wolkowitz \cite{JW90} and of Attouch and Brezis \cite{AB86}, we were able to distill a direct proof for that particular case avoiding subdifferentials. It is ``self-contained'', although it uses the Krein--Smulian Theorem from functional analysis.

\begin{lemma}
Let $R$ and $S$ be two closed convex cones in a real Banach space $E$. If $R-S$ equals the whole space $E$, then $(R\cap S)^{\ast} = R^{\ast} + S^{\ast}$.
\end{lemma}

\begin{proof}
As is explained above, the proof hinges upon showing that $R^{\ast}+S^{\ast}$
is already a weak-$\ast$ closed subset of $E'$. In view of the Krein--Smulian theorem, it suffices to prove that $(R^{\ast} + S^{\ast})\cap B(0,r)$ is weak-$\ast$ closed for every $r>0$.

Let $r>0$ and consider the set $H_r \coloneqq \{(f,g) \in E' \times E': f\in R^{\ast}, g\in S^{\ast}, \norm{f+g} \le r\}$. We show that $H_r$ is pointwise bounded. Let $(x,y) \in E\times E$; then $y-x \in E=R-S$, so that $y-x = u-v$ for some $u \in R$, $v \in S$, and also $x-y \in E =R-S$, so that $x-y=u'-v'$ for some $u' \in R$, $v' \in S$. Now for any $(f,g) \in H_r$ we have that
\[
	\langle f, x\rangle + \langle g, y\rangle =  \langle f+g, x+u\rangle -\langle f, u\rangle - \langle g, v\rangle \le r\norm{x+u}.
\]
and similarly
\[
	\langle f, x\rangle + \langle g, y\rangle \ge -r\norm{y-v'} .
\]
It follows that $|\langle f, x\rangle + \langle g, y\rangle |$ stays bounded for varying $(f,g)$, the bound depending only on $(x,y) \in E \times E$.

Hence, by the uniform boundedness principle, $H_r$ is strongly bounded, too. As it is also clearly weak-$\ast$ closed, it is weak-$\ast$ compact. But then it follows that also $(R^{\ast} + S^{\ast})\cap B(0,r)$ is weak-$\ast$ compact, as it is the image of $H_r$ under the weak-$\ast$ continuous addition map
\[
	+: E' \times E' \to E': (f,g) \mapsto f+g.
\]
\end{proof}

\section{The proof of the main duality results and further discussion}\label{sec:Main proof}

We are now ready to prove the main results, announced in the Introduction. First we show that we may restrict ourselves to functions in $X(G)$ in the Tur\'an problem.

\begin{lemma}
\label{Y admissible}
For $\Omega$ a centrally symmetric open neighborhood of $0$ we have
\[
	\MT(\Omega) = \sup\biggl\{\int_G f\dif m: f \in X(G), \quad f(0)=1, \quad f=0 \, \text{ {\rm on} } \, G\setminus \Omega, \quad f \gg 0 \biggr\}.
\]
\end{lemma}
\begin{proof}
Let $f$ be an admissible function, i.e. $f \in C(G, \R)\cap L^1(G,\R)$ with $f(0)=1$, $f=0$ outside $\Omega$ and $\hat{f}\ge0$. As both $f$ and $\hat{f}$ are real-valued, $f$ is even.

If $\supp f$ is compact, then $f\in SW$. Indeed, we also have that $\hat{f} \in L^1(\hat{G})$ and $C_c(G)\cap A(G) \subseteq S_0(G) \subseteq SW(G)$.

Suppose now that $\supp f$ is not compact. Let $\eps>0$ be arbitrary, and let $K$ be a compact set such that $\int_K f \dif m \ge \int_G f\dif m - \eps$. Next, we use Lemma 3.2 of \cite{C-paper} to find a compact centrally symmetric set $K'$ such that its associated ``triangle function" $k \coloneqq \frac{1}{m(K')} \mathbf{1}_{K'}\ast \mathbf{1}_{K'}$ satisfies $h \ge 1-\eps$ on $K$. Then the function $fk$ is admissible and is compactly supported, hence $fk \in X(G)$. Now
\[
	\int_G fk \dif m \ge \int_K fk \dif m \ge (1-\eps)\int_G f\dif m - \eps(1-\eps).
\]
As $\eps$ was arbitrary, it follows that we can approximate $\int_G f \dif m$ by the integrals of admissible functions from $X(G)$.
\end{proof}

\begin{theorem}\label{th:LP duality theorem} Let $\Omega$ be a centrally symmetric open neighborhood of $0$. Then
\[
	\MT(\Omega)=\MT^*(\Omega).
\]
\end{theorem}

\begin{proof}
We first apply Lemma \ref{Y admissible} and Lemma \ref{general duality} with $E=X$, $C = Q_{\Omega}\cap P$, $\rho = -\dif m$, and $\sigma = \delta_0$, which is strictly positive on $C$. Indeed, any positive definite function $g$ satisfies $\abs{g(x)} \le g(0)$, so $g(0) = 0$ happens only if $g=0$. It follows that
\begin{align*}
	\MT(\Omega) 	&= -\inf\biggl\{-\int_G f(x)\dif m(x): f\in Q_{\Omega}\cap P, f(0) = 1\biggr\} \\
				&= -\sup\bigl\{s\in \R: -\dif m - s\delta_0 \in (Q_{\Omega}\cap P)^{\ast}\bigr\}.
\end{align*}
Next we combine Lemmas \ref{J-W} and \ref{Q-P=Y} to obtain $(Q_{\Omega}\cap P)^{\ast} = Q_{\Omega}^{\ast} + P^{\ast}$. The dual cone $P^{\ast}$ consists of all real positive definite mild distributions. If $\nu$ is such a mild distribution, then $\hat{\nu}$ is a Radon measure, as it is a positive distribution. Moreover, it is translation-bounded, too. Indeed, let $K$ be an arbitrary compact in $\hat{G}$ and $f\in SW(\hat{G})$ with $f\ge0$ and $f\ge 1$ on $K$. Then for every $\gamma \in \hat{G}$,
\[
	\abs{\hat{\nu}}(K+\gamma) = \hat{\nu}(K+\gamma) \le \langle \hat{\nu}, T_{\gamma}f\rangle \le \norm{\hat{\nu}}_{SW'}\norm{T_{\gamma} f}_{SW} = \norm{\hat{\nu}}_{SW'}\norm{f}_{SW}.
\]
In other words, $\abs{\hat{\nu}}(K+\gamma)$ is bounded independent of $\gamma$. Hence
\[
	P^{\ast} = \{\hat{\mu}: \mu \text{ even positive translation-bounded measure on } \hat{G}\}.
\]
Regarding the dual cone of $Q_{\Omega}$ we have
\[
	Q_{\Omega}^{\ast} = \bigl\{\nu \in X': \langle \nu, f \rangle \ge 0 \text{ whenever } f\in Q_{\Omega}\bigr\}
					= \bigl\{\nu \in X': \langle \nu, f \rangle = 0 \text{ whenever } f\in Q_{\Omega}\bigr\}.
\]
This follows from the fact that $Q_{\Omega}$ is a subspace, so $f\in Q_{\Omega}$ implies $\langle \nu, f\rangle \ge 0$ and $\langle \nu, -f\rangle \ge 0$. Recalling Definition \ref{vanishing}, $Q_{\Omega}^{\ast}$ consists precisely of the (even real) mild distributions $\nu\in X'$ which vanish strongly on $\Omega$.

Summarizing, we have
\[
	\MT(\Omega) = \MT^*(\Om) \coloneqq \inf \Sigma, \quad \text{where} \quad \Sigma \coloneqq \bigl\{s\in \R: -\dif m + s\delta_0 \in Q_{\Omega}^{\ast} + P^{\ast}\bigr\}.
\]
\end{proof}

\begin{remark}
We have that $\Sigma$ is empty if and only if $\MT(\Omega) = \infty$, in which case $\MT^{\ast}(\Omega) = \inf \varnothing = \infty$ by convention.
\end{remark}

\begin{theorem}\label{th:multiplicative duality theorem}
Let $\Omega$ be a centrally symmetric open neighborhood of $0$. Then
\[
	\MT(\Omega)\MT'(\Omega) = 1 \quad \text{if} \quad \MT(\Om) < \infty, \quad \MT'(\Om) = 0 \quad \text{else}.
\]
\end{theorem}

\begin{proof}
Suppose first that $\MT(\Om) < \infty$. Then $\Sigma \neq \varnothing$. We show that $\inf \Sigma = 1/\MT'(\Omega)$. Let $s\in \Sigma$ and write $-\dif m + s\delta_0 = \tau + \pi$ with $\tau\in Q_{\Omega}^{\ast}$, $\pi \in P^{\ast}$. As $-\dif m \not\in Q_{\Omega}^{\ast} + P^{\ast}$ (indeed, $\langle-\dif m, \frac{1}{m(V)}\mathbf{1}_V\ast\mathbf{1}_V\rangle < 0$ and that test function is admissible if $V$ is open, centrally symmetric, and relatively compact with $V+V\subseteq \Omega$), we have $s>0$. Set
\[
	\nu = \delta_0 - \frac{1}{s}\tau = \frac{1}{s}\pi + \frac{1}{s}\dif m.
\]
Then $\nu$ is positive definite, $\hat{\nu}$ is a positive translation-bounded measure, and $\nu-\delta_0$ vanishes strongly on $\Omega$, so that $\nu$ belongs to the family of mild distributions appearing in the definition \eqref{Tprimedef} of $\MT'(\Om)$. Also, $\hat{\nu}(\{0\}) = \frac{1}{s}(\hat{\pi}+\delta_0)(\{0\}) \ge 1/s$. Hence $\MT'(\Om)\ge 1/s$ (and in particular $\MT'(\Om) > 0$), i.e., $1/\MT'(\Omega) \le s$, and taking infimum over all such $s$ yields $1/\MT'(\Omega) \le \inf\Sigma$.

Conversely, if a positive definite mild distribution $\nu \in X'$ is such that $\nu = \delta_0 + \tau$ with $\tau$ vanishing strongly on $\Omega$, then write $\hat{\nu} = r\delta_0 + \mu$ with $r \ge 0$ and $\mu$ a positive translation-bounded measure with $\mu(\{0\})=0$. If $r>0$, It follows that
\[
	\frac{1}{r}\delta_0 - \dif m = -\frac{1}{r}\tau + \frac{1}{r}\hat{\mu} \in Q_{\Omega}^{\ast} + P^{\ast},
\]
so $1/r \in \Sigma$ and $\inf \Sigma \le 1/r$. Since $\MT'(\Om)>0$, there are such mild distributions with $r>0$. Taking infimum of the right hand side over all admissible $r$ yields $\inf\Sigma \le \MT'(\Omega)$, and so $\MT(\Omega)\MT'(\Omega) = 1$.

Suppose now that $\MT(\Om)=\infty$ and so $\Sigma = \varnothing$. If there were an admissible mild distribution $\nu$ with $r = \hat{\nu}(\{0\}) > 0$, the preceding argument would yield $1/r \in \Sigma$, which is impossible. Hence $\MT'(\Om) = 0$.
\end{proof}

\medskip

One might wonder what happens if one replaces strong vanishing with vanishing in $\MT'(\Omega)$. Let
\[
	\MT_0'(\Omega) \coloneqq \sup\Bigl\{\hat{\nu}(\{0\}): \nu \in X', \nu \gg 0,\, \nu = \delta_0 + \tau \text{ with } \supp \tau\subseteq G\setminus \Omega\Bigr\}.
\]
If $G\setminus \Omega$ is of spectral synthesis then $\MT_0'(\Omega) = \MT'(\Omega)$, so in particular we obtain
\begin{corollary}
\label{duality for S-sets}
Let $\Omega$ be a centrally symmetric open neighborhood of $0$ such that $G\setminus \Omega$ is of spectral synthesis. Then
\[
	\MT(\Omega) \MT'_0(\Omega)=1 \quad \text{if} \quad \MT(\Om)< \infty, \quad \MT'_0(\Om)=0 \quad \text{{\rm else}}.
\]
\end{corollary}
If $G\setminus \Omega$ is not of spectral synthesis, then the set of mild distributions vanishing strongly on $\Omega$ is strictly contained in the set of mild distributions vanishing on $\Omega$. Although currently no set $\Omega$ is known for which $\MT'_0(\Omega) > \MT'(\Omega)$, we cannot exclude this possibility and hence we also cannot exclude that $1/\MT'_0(\Omega) < \MT(\Omega)$. What we \emph{can} do is to interpret $\MT'_0(\Omega)$ as the dual problem of a slightly modified Tur\'an problem.

If we suggestively write
\[
	Q_{0, \Omega}^{\ast} \coloneqq \{\nu \in X': \supp\nu \subseteq G\setminus \Omega\},
\]
then clearly $Q_{0, \Omega}^{\ast}$ is the dual cone of the subspace of all functions $f$ with $\supp f \subseteq \Omega$. However, in general this subspace is not closed, and as we require closed sets in the Jeyakumar--Wolkowicz lemma \ref{J-W}, we set
\[
	Q_{0,\Omega} \coloneqq \overline{\{f\in X: \supp f \subseteq \Omega\}}.
\]
Also its dual cone satisfies $(Q_{0,\Omega})^{\ast} = Q_{0, \Omega}^{\ast}$ (and there is no inconsistency in notation).
If $G\setminus \Omega$ is not of spectral synthesis, then $Q_{0, \Omega} \subsetneq Q_{\Omega}$. We now set
\[
	\MT_0(\Omega) \coloneqq \sup\biggl\{\int_G f(x)\dif m(x): f\in Q_{0,\Omega} \cap P,\, f(0)=1\biggr\},
\]
and the same proof as that of Theorem \ref{th:multiplicative duality theorem} shows that $\MT_0(\Omega)\MT'_0(\Omega)=1$ (and $\MT'_0(\Om) = 0$ if $\MT_0(\Om) = \infty$). The functions appearing in the set above are those which are positive definite, normalized to $f(0)=1$, and are the limits in $X$ of functions with support contained in $\Omega$. Note that it is not required that these approximations are themselves positive definite (or even normalized for that matter).

Finally, one can also define
\[
	\MT_{00}(\Omega) \coloneqq \sup\biggl\{\int_G f(x)\dif m(x): f \in P,\, f(0)=1,\, \supp f \subseteq \Omega\biggr\}.
\]
Obviously
\[
	\MT_{00}(\Omega) \le \MT_0(\Omega) \le \MT(\Omega),
\]
but it is not clear whether any of these inequalities can be strict. It is also not clear what a ``correct" formulation for the dual problem for $\MT_{00}(\Omega)$ should be.

\medskip

One of the simplest sets which is not of spectral synthesis is the example of Schwartz, i.e., the unit sphere in $\R^d$, $d\ge 3$. Setting $G=\R^d$ with the usual addition and
\[
	\Omega = B(0,2) \setminus \mathbb{S}^{d-1},
\]
i.e., the open ball centered at the origin with radius $2$ minus the unit sphere, we have that $\R^d\setminus \Omega$ is not of spectral synthesis.
\begin{problem}
Do we have $\MT_0\bigl(B(0,2) \setminus \mathbb{S}^{d-1}\bigr) = \MT\bigl(B(0,2) \setminus \mathbb{S}^{d-1}\bigr)$ or even $\MT_{00}\bigl(B(0,2) \setminus \mathbb{S}^{d-1}\bigr) = \MT\bigl(B(0,2) \setminus \mathbb{S}^{d-1}\bigr)$?
\end{problem}

\medskip

In \cite{KLM25}, strong duality is shown for the Tur\'an problem for subsets $\Omega$ of $\R^d$ which satisfy an additional geometric condition, namely that \emph{$\Omega$ has a continuous boundary}. The authors define this as the property that for every point $x\in \partial\Omega$ there exists an open ball $B$ centered at $x$, an orthogonal linear transformation $T:\R^d \to \R^d$, and a continuous function $\psi: \R^{d-1} \to \R$ such that
\[
	\Omega\cap B = \bigl\{T(x_1, \dotsc, x_d): x_d < \psi(x_1, \dotsc, x_{d-1})\bigr\} \cap B.
\]	
It is mentioned that every open bounded convex set has continuous boundary. Note however that $\Omega = B(0,2) \setminus \mathbb{S}^2$ does not satisfy this property\footnote{In view of this example, a better name is perhaps that $\Omega$ has the local continuous epigraph property.}.

They subsequently show a strong duality result for the Tur\'an problem for such open $\Omega$, where in the dual formulation they consider positive definite tempered distributions $\alpha \in \mathcal{S}'(\R^d)$ which are such that $\alpha-\delta_0$ is supported on $\R^d \setminus \Omega$. From their Lemma 4.5 it follows that $\hat{\alpha}$ is then a translation-bounded measure, so in particular $\alpha \in SW'(\R^d)$.

Inspecting their proof (in particular \cite[Lemma 4.4]{KLM25}), one sees that the complement of an open set with continuous boundary is a set of spectral synthesis. In particular, $\MT'_0(\Omega) = \MT'(\Omega)$, and their strong duality theorem is a consequence of our Corollary \ref{duality for S-sets}.
\medskip

It is also interesting to compare our Theorem \ref{th:LP duality theorem} and Theorem 16 in \cite{AB-paper}, if both apply, i.e., when $G$ is a \emph{compact} Abelian group, the goal function is simply the Haar integral, and we consider the Tur\'an problem (i.e., $\Op=\On$ in the notation of \cite{AB-paper}). In this case, Theorem 16 of \cite{AB-paper} yields that on compact groups with $\Om$ satisfying assumption O\footnote{Recall that Assumption O is the statement that in any neighbourhood $U$ of an arbitrary point $x$ of $\partial \Omega$, we have $m_G(U \setminus \Omega)>0$.}, the primal problem can be set up so that the dual problem becomes \eqref{Tprimedef} with $\nu$ and $\tau$ merely belonging to the space of Radon measures $M(G)$ instead of $SW'(G)$ (and with strong vanishing replaced by vanishing). Also strong duality is shown in that case. Even when $G$ is compact, $SW'(G) \neq M(G)$ (except in the case that $G$ is finite), so we don't recover this result. However, it seems that Assumption O is crucial in the proof of their duality result, and it is unclear if this duality result phrased with measures remains true if Assumption O is dropped.

We were unable to restrict to measures in the compact case in our setup. The dual cone intersection formula, at the heart of our method (and of \cite{C-paper}, which we follow in this regard) requires the use of the smaller space $SW(G)$: the condition in the Jeyakumar--Wolkowitz Lemma we could not prove for $C(G)$; moreover, it might be false for that space.

In the non-compact case, it seems that no topological conditions on $\Om$ help to have a reasonable dual problem only involving measures. Indeed, in \cite{Gabardo} it is shown that even in case of the unit ball in $\R^d$ (which is certainly a ``nice set''), a dual maximizer exists and moreover that it is not a measure. Gabardo's construction of this maximizer is unique among spherically symmetric distributions, so \emph{any} maximizer is not a measure, since otherwise its spherical average would also be a measure, which is impossible as it should equal Gabardo's maximizer.

\section{The existence of maximizers}\label{sec:maximizers}

Existence of maximizers for the (primal) Tur\'an problem was established by Berdysheva, Ramabulana, and R\'ev\'esz \cite{ExpoMath} in case that $\Omega$ with $m(\Om)<\infty$ is boundary-coherent, meaning that $\partial \Omega \subseteq \overline{(G\setminus \overline{\Omega})}$. Note that if $\Om$ is relatively compact, then any admissible function is in our space $X$, so also the maximizer(s) provided by this result are in $X$. In \cite{KLM25} it was shown that the dual problem in $\R^d$ for a set with continuous boundary also exhibits maximizers. Note that this continuous boundary condition entails boundary coherence, so that existence of the maximizer in the primal problem for sets with continuous boundary follows from \cite{ExpoMath}. In \cite{AB-paper} the even lighter Assumption O was introduced, and one can check easily that existence of an extremizer in the primal problem follows also under this condition -- the argument of \cite{ExpoMath} goes through. Indeed, there in the main argument the construction led to an almost everywhere pointwise convergent sequence $f_n\to f$, where all the $f_n$ were admissible, in particular vanishing outside $\Omega$; also continuity of $f$ was ascertained. The only point where the topological condition was required, was the proof that also $f$ vanishes outside $\Omega$. Now the reader will have no difficulty in seeing that also Assumption O suffices for that. (Given that $f$ may not be a limit of values of $f_n$ at a locally Haar null set, positive measure in the assumption seems to be essentially necessary.)

We now show that maximizers exist for the dual Tur\'an problems $\MT'(\Omega)$ and $\MT'_0(\Omega)$ too, without any topological condition on $\Omega$. The proof follows closely that of \cite[Theorem 4.9]{KLM25}.

\begin{theorem}
For the dual Tur\'an problem $\MT'(\Omega)$ (resp.\ $\MT'_0(\Omega)$), there exists a mild distribution $\nu$ satisfying $\hat{\nu}(\{0\}) = \MT'(\Omega)$ (resp. $\hat{\nu}(\{0\}) = \MT_0'(\Omega)$).
\end{theorem}

\begin{proof}
First consider an even real-valued function $f \in SW$ with compact support contained in $\Omega$ and with $\int f = 2$. Since $\hat{f}$ is continuous and $\hat{f}(0)=2$, there exists a compact neighborhood $K$ of the origin in $\hat{G}$ such that $\hat{f} \ge 1$ on $K$.

Using this function $f$, we show that the Fourier transforms of the admissible mild distributions form a norm-bounded set of translation-bounded measures with respect to the norm
\[
	\norm{\mu}_K = \sup_{\gamma\in \hat{G}}\abs{\nu}(\gamma+K).
\]
Indeed, if $\nu = \delta_0 + \tau \in SW'$ is admissible, then
\[
	\abs{\hat{\nu}}(\gamma+K) = \int_{\hat{G}}\mathbf{1}_K(\chi-\gamma)\dif \hat{\nu}(\chi) \le \int_{\hat{G}}\hat{f}(\gamma-\chi)\dif\hat{\nu}(\chi) = (\hat{f}\ast\hat{\nu})(\gamma) = f(0).
\]
Here, the last equality follows from $\hat{f}\ast\hat{\nu} = \hat{f\nu} = \hat{f(0)\delta_0}$, which holds since $f$ is supported in $\Omega$ and $\nu$ is admissible. Indeed, let $g\in SW$ be arbitrary, then
\[
	\langle f\nu, g\rangle = \langle\nu, fg\rangle = f(0)g(0) + \langle\tau, fg\rangle = f(0)\langle \delta_0,g\rangle,
\]
as $fg$ is supported in $\Omega$ and $\tau$ vanishes on $\Omega$.

\medskip

Let now $\nu_j$ be a sequence of admissible mild distributions with $\hat{\nu_j}(\{0\}) \to \MT'(\Omega)$ (resp.\ $\to \MT_0'(\Omega)$). By the Banach--Alaoglu theorem it follows that the sequence $\hat{\nu_j}$ has a weak-$*$ limit point $\mu$ in $M_{\infty}(\hat{G})$, viewed as the dual of $W(\hat{G})$. By passing to a suitable subsequence  also denoted by $\hat{\nu_j}$, we have $\hat{\nu_j} \to \mu$ in the weak-$\ast$ topology. Clearly $\mu$ is a positive measure. By regularity we have that
\[
	\mu(\{0\}) = \inf\bigl\{ \langle \mu, f\rangle: f\in C_c(\hat{G}) \text{ with } f\ge 0 \text{ and } f(0) \ge 1\bigr\}.
\]
Letting $\eps>0$ be arbitrary we may select such an $f$ so that
\[
	\mu(\{0\}) \ge \langle \mu, f\rangle - \eps = \lim_{j\to \infty} \langle \hat{\nu_j}, f\rangle -\eps \ge \lim_{j\to\infty} \hat{\nu_j}(\{0\}) - \eps = \MT'(\Omega) - \eps
	\quad (\text{resp. } \MT'_0(\Omega) - \eps).
\]
In the second to last step we used that the $\hat{\nu_j}$ are \emph{positive} measures. As $\eps$ was arbitrary we obtain $\mu(\{0\}) \ge \MT'(\Omega)$ (resp.\ $\mu(\{0\}) \ge \MT_0'(\Omega)$).

Set $\nu \coloneqq \mathcal{F}^{-1}(\mu) \in SW'$; this will be the sought-after maximizer. It remains to verify that $\nu= \delta_0 + \tau$ where $\tau$ vanishes strongly (resp. vanishes) on $\Omega$. This will then also force $\mu(\{0\}) \le \MT'(\Omega)$ and hence $\mu(\{0\}) = \MT'(\Omega)$ (resp.\ $\mu(\{0\}) = \MT_0'(\Omega)$).

Let $g\in SW$ be such that $g=0$ on $G\setminus \Omega$ (resp.\ $\supp g\subseteq \Omega)$. As the $\nu_j$ are admissible mild distributions and noting that $\hat{g}$ belongs to $W(\hat{G})$, we have
\[
	\langle \nu-\delta_0, g\rangle = \langle \mu-1, \hat{g}\rangle = \lim_{j\to\infty} \langle \hat{\nu_j} -1, \hat{g}\rangle = \lim_{j\to\infty} \langle \nu_j - \delta_0, g\rangle = 0.
\]
\end{proof}

If $\Omega$ is not boundary-coherent, it is not clear whether there exist maximizers for the primal Tur\'an problem. A similar (weak-$\ast$) compactness argument can be applied to obtain a candidate maximizer, but one cannot guarantee that such a limit function is actual \emph{admissible} for the primal Tur\'an problem when $\Omega$ is not boundary-coherent. (In fact, it is boundary-coherence -- or even Assumption O -- that allows one to verify the admissibility of the obtained candidate maximizer.) We illustrate this with the following example.
\begin{example}
Let $G = \R$ and $\Omega = (-2,2)\setminus \{-1,1\}$, an open set which does not satisfy Assumption O. There holds $\MT(\Omega) = \MT_0(\Omega) = \MT'(\Omega) = \MT'_0(\Omega) = 1$, which can be seen from the maximizer and dual maximizer
\[
	f(x) = \Delta(x) \coloneqq (1-\abs{x})_+, \quad \nu(x) = \sum_{n\in \Z}\delta_n(x).
\]
There are many other maximizers, and one can construct a sequence of admissible functions converging weak-$\ast$ to a non-admissible function. Namely, set
\[
	f_\lambda(x) = \frac{1}{2}\Delta(x/2) + \frac{1}{2}\Bigl[\Delta(\lambda x) - \frac{1}{2}\Bigl(\Delta(\lambda(x-1)) + \Delta(\lambda(x+1))\Bigr)\Bigr], \quad \lambda > 2.
\]
We have $\int f_\lambda = 1$ and $f_\lambda \to (1/2)\Delta(x/2)$ as $\lambda\to\infty$ in the weak-$\ast$ topology of $C_c(\R)' \cong M(\R)$, of $L^2(\R)' \cong L^2(\R)$, and of $L^1(\R)' \cong L^{\infty}(\R)$, for example. There holds that $\int (1/2)\Delta(x/2) = 1$, but this limit function does not vanish at $\pm 1$ and its value at the origin is not $1$, so it is not admissible.
\end{example}

The above example does have maximizers but also illustrates that limits of admissible functions are not necessarily admissible. One can show -- as it is done in \cite{ExpoMath} -- that if a weak-$\ast$ limit $f$ of admissible functions satisfies $f(0)=1$, then necessarily $f$ is admissible as well.

\medskip

Finally we will mention some identities which can be useful. To start, let us recall some basic facts. For $f\in SW$ and $\nu\in SW'$, the product and convolution is well-defined:
\begin{gather*}
	f\cdot \nu \in SW': \langle f\cdot \nu, g\rangle = \langle \nu, fg\rangle, \quad g \in SW\\
	f\ast \nu \in C_b(G): (f\ast \nu)(x) = \langle \nu(y), f(x-y)\rangle. 	
\end{gather*}
These operations also behave as expected with respect to the Fourier transform: $\hat{f\ast\nu} = \hat{f}\hat{\nu}$ and $\hat{f\nu} = \hat{f}\ast\hat{\nu}$.

\begin{proposition} If $f$ and $\nu$ are an admissible function and mild distribution for the Tur\'an problem and its dual respectively, then $\abs{f * \nu } \le 1$. Moreover, $f\ast \nu = 1$ identically if and only if both $f$ and $\nu$ are maximizers.
\end{proposition}

\begin{proof}
If $f$ and $\nu$ are an admissible function and mild distribution for the Tur\'an problem and its dual respectively, then $f\nu = \delta_0$ and so $\hat{f}\ast\hat{\nu}=1$. Also, $f\ast\nu$ is a positive-definite continuous function, as its Fourier transform is the positive translation-bounded measure $\hat{f}\hat{\nu}$. Hence we have (recalling that $f$ is even)
\[
	\abs{(f\ast\nu)(x)} \le (f\ast\nu)(0) = \langle \nu, f\rangle = f(0) = 1.
\]

Next
\[
	\hat{f}\hat{\nu}(\{0\}) = \hat{f}(0)\hat{\nu}(\{0\}) \le \MT(\Omega)\MT'(\Omega) = 1,
\]	
with equality if and only if $f$ and $\nu$ are maximizers for the primal and dual problem respectively. So, $f\ast \nu = 1$ implies that $\hat{f\ast\nu} = \hat{f}\hat{\nu} = \delta_0$ and so that $f$ and $\nu$ are both maximizers. Conversely, if $f$ and $\nu$ are maximizers, then $\hat{f}\hat{\nu} = \delta_0 + \pi$ for a certain positive measure $\pi$ (with $\pi(\{0\})=0$), and consequently, $(f\ast\nu)(x) = 1 + g(x)$, where $g$ is a positive-definite bounded continuous function satisfying $g(0)=0$. This is only possible if $g$ is identically zero and so $f\ast\nu=1$ and $\hat{f}\hat{\nu} = \delta_0$.
\end{proof}

\section{The generalized Delsarte problem}\label{sec:generalized}

Instead of prescribing the closed set $G\setminus \Omega$ on which admissible functions must vanish, one can more generally prescribe closed sets $A$ and $B$ on which admissible functions must be non-positive and non-negative respectively. Then for an open set $\Omega$ the Tur\'an problem corresponds to the choice $A=B=G\setminus \Omega$, while the Delsarte problem corresponds to the choice $A = G\setminus \Omega$, $B=\varnothing$.

For an arbitrary symmetric set $A\subseteq G$, let us write
\[
	C_A \coloneqq \{f\in X: f(x) \ge 0 \text{ for every } x\in A\}
\]
If $A$ and $B$ are closed symmetric subsets of $G$ with $0\notin A$, following \cite{ExpoMath} we consider the generalized Delsarte-type problem of determining
\[
	\MD(A,B) \coloneqq \sup\biggl\{\int_G f \dif m: f\in X,\, f \in -C_A\cap C_B\cap P,\, f(0)=1\biggr\}.
\]

One may check that Lemma \ref{Q-P=Y} also holds with $-C_A\cup C_B$ replacing $Q_{\Omega}$, and hence Lemmas \ref{general duality} and \ref{J-W} yield
\[
	\MD(A,B) = \inf\bigl\{s\in \R: -\dif m + s\delta_0 \in (-C_A\cap C_B)^{\ast} + P^{\ast}\bigr\}.
\]
Similarly as in the proof of Theorem \ref{th:multiplicative duality theorem}, one obtains the duality theorem that
\[
	\MD(A,B)\MD'(A,B) = 1,
\]
where
\[
	\MD'(A,B) = \sup\Bigl\{\hat{\nu}(\{0\}): \nu \in X',\, \nu\gg 0, \,\nu = \delta_0 - \tau \text{ with } \tau \in (-C_A \cap C_B)^{\ast}\Bigr\}.
\]

The remaining challenge here is giving a description of the dual cone $(-C_A \cap C_B)^{\ast}$. There holds that $(C_A)^{\ast}$ consists precisely of the elements $\mu \in X'$ which are positive translation-bounded measures such that $\mu(G\setminus A)=0$. It is easy to see that
\begin{equation}
\label{inclusion dual cone}
	-C_A^{\ast} + C_B^{\ast} + Q_{G\setminus(A\cap B)}^{\ast} \subseteq (-C_A \cap C_B)^{\ast}.
\end{equation}
Indeed, if $\mu_A$ and $\mu_B$ are positive translation-bounded measures on $A$ and $B$ respectively, and $\nu$ is a mild distribution which strongly vanishes on $G\setminus(A\cap B)$, then
\[
	\langle -\mu_A + \mu_B + \nu, f\rangle \ge 0
\]
for every $f \in -C_A \cap C_B$, upon noting that such an $f$ necessarily vanishes on $A\cap B$.

However, the inclusion \eqref{inclusion dual cone} is not necessarily an equality. Indeed, consider $G=\R^3$, $A = \R^3 \setminus B(0,1)$ and $B = \overline{B}(0,1)$. Let us denote by $\sigma_r$ the normalized surface measure on the sphere of radius $r$:
\[
	\langle \sigma_r, f\rangle = \frac{1}{4\pi}\int_0^{2\pi}\int_0^{\pi}f(r\cos\vphi \sin\theta, r\sin\vphi \sin\theta, r\cos\theta) \sin\theta \dif\theta\dif \vphi.
\]
This is a bounded measure whose Fourier transform is the radial function
\[
	\hat{\sigma_r}(\xi) = \frac{\sin(r\rho)}{r\rho}, \quad \rho = \norm{\xi}.
\]

We claim that minus the radial derivative of this surface measure,
\begin{equation}
\label{derivative surface measure}
	\tau = -\frac{\partial \sigma_r}{\partial r}\biggr\rvert_{r=1} = \lim_{\eps \to 0} \frac{\sigma_{1-\eps} - \sigma_{1+\eps}}{2\eps}
\end{equation}
defines an element of $X'$ and belongs to $(-C_A \cap C_B)^{\ast}$. Here the limit is taken in the weak$*$ topology. This is easiest seen on the Fourier side, where clearly
\[
	\frac{1}{2\eps}\biggl(\frac{\sin ((1-\eps)\rho)}{(1-\eps)\rho}-\frac{\sin((1+\eps)\rho)}{(1+\eps)\rho}\biggr) \to \frac{\sin \rho}{\rho} - \cos \rho
\]
in the weak$\ast$ topology of $SW'(\hat{\R^3})$. As the Fourier transform is a weak$\ast$-weak$\ast$ continuous operator, the weak$\ast$-limit of $(\sigma_{1-\eps} - \sigma_{1+\eps})/(2\eps)$ exists and is given by the inverse Fourier transform of the bounded function $\frac{\sin \rho}{\rho} - \cos \rho$, and so clearly defines an element of $SW'(\R^3)$. As all the measures $(\sigma_{1-\eps} - \sigma_{1+\eps})/(2\eps)$ (with $0 < \eps < 1$) clearly belong to $(-C_A \cap C_B)^{\ast}$, so does their limit.

On the other hand, $\tau$ does not belong to $-C_A^{\ast} + C_B^{\ast} + Q_{G\setminus(A\cap B)}^{\ast}$. If $\tau = -\mu_A + \mu_B + \nu$ with $\mu_A$ and $\mu_B$ positive translation-bounded measures supported on $\R^3\setminus B(0,1)$ and $\overline{B}(0,1)$ respectively and $\nu$ strongly vanishing on $\R^3\setminus \mathbb{S}^2$, then $\mu_A = \mu_B + \nu -\tau$ would vanish on $\R^3\setminus \overline{B}(0,1)$ and hence be supported on $\mathbb{S}^2$. But for measures there is no distinction between vanishing and strongly vanishing, so $\mu_A$ should be strongly vanishing on $\R^3 \setminus \mathbb{S}^2$. Similarly, $\mu_B$ should be strongly vanishing on $\R^3 \setminus \mathbb{S}^2$, but this then implies that also $\tau$ is strongly vanishing on $\R^3 \setminus \mathbb{S}^2$, which it clearly is not.

\medskip

Other examples can be given to illustrate that it is in general hard to ``pin down"  what $(-C_A \cap C_B)^{\ast}$ is. Consider for instance, with $G$, $A$, $B$ as before, the mild distribution
\[
	\tau = \sum_{n=2}^{\infty}\biggl(\frac{n-1}{n^2}\sigma_{1-1/n} - \frac{n+1}{n^2}\sigma_{1+1/n}\biggr),
\]
where the series is interpreted as the weak$\ast$-limit of its partial sums. That this limit exists can once again be seen from the Fourier transform:
\[
	\hat{\tau}(\rho) = \sum_{n=2}^{\infty} \frac{\sin((1-1/n)\rho) - \sin((1+1/n)\rho)}{n\rho}.
\]
This series converges uniformly to a bounded function, and so its inverse Fourier transform $\tau$ is a well-defined element of $SW'(\R^3)$. From the limit description it is again clear that $\tau$ belongs to the dual cone $(-C_A \cap C_B)^{\ast}$. Its positive and negative parts, $\sum_{n=2}^{\infty}\frac{n-1}{n^2}\sigma_{1-1/n}$ and $\sum_{n=2}^{\infty}\frac{n+1}{n^2}\sigma_{1+1/n}$, are however not translation-bounded measures; in fact they are not even Radon measures as they give infinite value to certain compact sets.

Intuitively one feels that every element of $(-C_A \cap C_B)^{\ast}$ should be decomposable as a positive measure on $B$ minus a positive measure on $A$ plus a mild distribution ``living" on $A\cap B$, but as the examples show, it is difficult to make this precise.

\subsection*{Acknowledgements}
The authors want to thank H. Feichtinger for enlightening discussions and useful references concerning the Feichtinger algebra and pointing out to us the ideal correspondence theorem mentioned in Subsection \ref{subsec: spectral}. The authors also wish to thank J. Vindas for interesting discussions regarding distributions and for providing the inspiration for our example $\nu \in S_0'(\R) \setminus SW'(\R)$ in Appendix
\ref{SW not S} below.

\subsection*{Declaration of generative AI use} No AI tools have been used in the preparation of the manuscript.

\appendix

\section{The space $SW$ does not equal $S_0$}\label{SW not S}

In this appendix we show\footnote{This is not true for all groups: if $G$ is discrete, then $S_0(G) = SW(G) = \ell^1(G)$, and if $G$ is compact, then $S_0(G) = SW(G) = \MF^{-1}(\ell^1(\hat{G}))$.}
%Similarly, $SW'(G)=S_0'(G)$ is possible -- in the compact case, both are the space of pseudomeasures $\MF^{-1}(L^{\infty}(\hat{G}))$.} 
that $S_0(\R)$ is strictly contained in $SW(\R)$ by constructing a function $f$ which belongs to $SW(\R)$ but not to $S_0(\R)$. Subsequently we also show that the dual spaces are distinct, too, by giving an explicit example of a mild distribution $\nu\in S_0'(\R)\setminus SW'(\R)$. The two constructions of elements from one and not belonging to the other are strongly related: the function $f$ found in $SW \setminus S_0$ will provide the means to show that the mild distribution $\nu \in S_0$, that we define below, cannot be a member of $SW'$.

\medskip

After a talk on this paper, it was pointed out to us by Feichtinger that $S_0(G) \subsetneq SW(G)$ was already established by Losert \cite{Losert80} for every group $G$ which is not compact or discrete. Nonetheless we decided to keep this appendix as it provides a concrete construction of elements belonging to one and not the other space.

\medskip
For $n\ge 3$, we let $f_n:\R\to\R$ be the function, whose graph is the trapezoid with large base from $[-1-1/n,1+1/n]$ in the real axis, and whose small base is the interval drawn from the point $(-1+1/n,1)$ to $(1-1/n,1)$ on the line $y=1$. Outside the large base, $f_n$ is defined to be zero, whereas on $(-1-1/n, -1+1/n)$ and $(1-1/n, 1+1/n)$ it connects the endpoints linearly. Obviously, the function $f_n$ can be written as the convolution $f_n = n \mathbf{1}_{[-1/n, 1/n]} * \mathbf{1}_{[-1,1]} $. Next we set
\begin{equation}\label{fdef}
	f(x) = \sum_{n=3}^{\infty} c_n f_n(x-x_n),
\end{equation}
where $(c_n)_n$ and $(x_n)_n$ are positive sequences to be determined. From the outset we impose that $\sum_{n\ge 3} c_n < \infty$ and that $(x_n)_n$ is an increasing sequence with $x_{n+1} > x_n + 6$, so that the supports of the translated copies of the $f_n$ are disjoint by at least $3$. These properties imply that $f \in W(\R)$. The $c_n$ and $x_n$ will be chosen so that $\hat{f} \in W(\R)$, too, but still $f\notin S_0(\R)$.  There holds
\[
\hat{f}(\xi) = \sum_{n=3}^{\infty}c_n \e^{-\I x_n\xi} \hat{f_n}(\xi) = \sum_{n=3}^{\infty} c_n\e^{-\I x_n\xi}\frac{n}{\xi^2}\sin(\xi)\sin\left(\frac{\xi}{n}\right).
\]
Note that this is an absolutely and uniformly converging series in view of $\sum_{n\ge 3} c_n < \infty$, so that in particular $\hat{f} \in C(\R)\cap L^\infty(\R)$.

First of all, note that $\norm{\hat{f_n}}_1 \asymp \log n$. So, if we choose $c_n$ so that $\sum_{n\ge 2} c_n \log n = \infty$, then $f \notin S_0(\R)$, because\footnote{See \cite{Ja18} for many equivalent norms on $S_0(G)$.} $\norm{f}_{S_0} \asymp \sum_{m=-\infty}^\infty \norm{\MF( f|_{[3m-3/2,3m+3/2]})}_{L^1} \ge \sum_{n=1}^\infty  \|\hat{f_{n}}\|_{L^1}$. Hence we can choose for instance
\[
	c_n = \frac{1}{n(\log n)^2}.
\]

Second, we will choose the $x_n$ so that $\hat{f} \in W(\R)$, too. Our claim is that the choice $x_n \coloneqq 2\pi n^{3/2}$ works for this purpose. If proven, this will give

\begin{proposition}
The function \eqref{fdef} with $c_n=1/(n(\log n)^2)$ and $x_n=2\pi n^{3/2}$ lies in $SW(\R) \setminus S_0(\R)$.
\end{proposition}

From the above preliminary remarks on the construction, we already know $f \in W(\R)$ and $f \not\in S_0(\R)$. It remains to see that $\hat{f} \in W(\R)$, which will follow from
\begin{equation}\label{fhatestimate}
	\abs{\hat{f}(\xi)} \ll \frac{1}{\abs{\xi}(\log \abs{\xi})^2} \quad( \abs{\xi} \to \infty) .
\end{equation}

So our aim is to demonstrate this estimate. The main tool will be the following standard van der Corput-type estimate.
\begin{lemma}\label{l:vdC}
Let $2\le N\le M\le 2N$ and $\xi>2$ be arbitrary. Then we have
\[
\sum_{N< n \le M}\e^{-2\pi\I \xi n^{3/2}}\ll \xi^{1/6}N^{3/4}.
\]
\end{lemma}
\begin{proof}
We use the van der Corput-type theorem from \cite[Theorem 6.9]{Te15} which says that
\[
	\sum_{N<n \le M}\e^{2\pi\I g(n)} \ll N\lambda^{1/6} + N^{1/2}\lambda^{-1/6}, \quad (N < M \le 2N),
\]
whenever $g$ is a smooth function such that $\abs{g'''(t)} \asymp \lambda$ on $[N, 2N]$. Applying this with $g(t) = -\xi t^{3/2}$ and $\lambda = \xi N^{-3/2}$, we obtain the lemma.
\end{proof}
Now we see to the claimed estimate on $\hat{f}$. Let $\xi \ge 2$ (the case $\xi \le -2$ is similar). We estimate the sum in several steps.

First, estimating all oscillatory factors trivially we obtain
\[
	\sum_{3\le n \le \xi}c_n \e^{-\I x_n \xi}\hat{f_n}(\xi) \ll \frac{1}{\xi^2}\sum_{3\le n \le \xi}\frac{n}{(\log n)^2} \ll \frac{1}{\xi(\log\xi)^2}.
\]
Next, in the range $n > \xi$ we use the approximation
\begin{gather*}
	\sin\biggl(\frac{\xi}{n}\biggr) = \frac{\xi}{n} + O\biggl(\biggl(\frac{\xi}{n}\biggr)^3\biggr).
\end{gather*}
So, the sum over $n>\xi$ can be written as
\[
	\sum_{n>\xi} \frac{\e^{-\I x_n \xi}}{n(\log n)^2}\cdot\frac{n}{\xi^2}\sin \bigl(\xi \bigr)\biggl(\frac{\xi}{n} + O\biggl(\biggl(\frac{\xi}{n}\biggr)^3\biggr)\biggr).
\]
The contribution of the error term is acceptable, since
\[
	\sum_{n>\xi}\frac{1}{n(\log n)^2}\cdot\frac{n}{\xi^2}\cdot \left(\frac{\xi}{n}\right)^3 = \sum_{n>\xi}\frac{\xi}{n^3(\log n)^2} \ll \frac{1}{\xi (\log \xi)^2}.
\]
It remains to estimate
\begin{equation}\label{oscillatingpart}
	G_\xi(\xi), \qquad \text{where in general} \quad G_u(\xi):= \frac{\sin\xi}{\xi}\sum_{n>u}\frac{\e^{-\I x_n \xi}}{n(\log n)^2}.
\end{equation}
Here we encounter the only point where we need to use the particular choice $x_n = 2\pi n^{3/2}$ of the sequence to get that there is sufficient uniform cancellation in the exponential sum $S(u,v) \coloneqq \sum_{u < n \le v}\e^{-\I x_n \xi}$. Applying Lemma \ref{l:vdC} we obtain by a dyadic splitting that
\begin{equation}\label{Suv}
	\sum_{N< n \le M}\e^{-2\pi\I \xi n^{3/2}}\ll \xi^{1/6}N^{3/4}\quad (N\le M\le 2N), \quad \text{and hence} \quad  S(u,v) \ll \xi^{1/6}v^{3/4}.
\end{equation}
Integrating by parts and inserting the above bound we are led to
\begin{equation}\label{partialsummation}
	\sum_{n > u} \frac{\e^{-\I x_n \xi}}{n(\log n)^2} = \int_{u}^{\infty}S(u,v)\biggl(\frac{1}{v^2(\log v)^2} - \frac{1}{v^2(\log v)^3}\biggr) \dif v \ll \frac{\xi^{1/6}}{u^{1/4}(\log u)^2}.
\end{equation}
Hence, for the remaining to be estimated part \eqref{oscillatingpart} we obtain
$ G_\xi(\xi)=\frac{\sin\xi}{\xi}\sum_{n>\xi}\frac{\e^{-\I x_n \xi}}{n(\log n)^2} \ll \frac{1}{\xi^{13/12}(\log \xi)^2}$,	
which is more than sufficient. Collecting our estimates establishes the bound \eqref{fhatestimate}, and therefore we obtain that $\hat{f} \in W(\R)$ and hence $f\in SW(\R)$, as wanted.

\medskip

Finally, we also give an example of a mild distribution $\nu \in S_0'(\R)$ which does not belong to $SW'(\R)$. The construction is inspired by a construction of J.\ Vindas\footnote{Oral communication to the authors in September 2026 in Budapest.}, and the proof that it is not in $SW'(\R)$ makes use of our above example $f$.

We let
\[
	g: \R \to \R: \xi \mapsto \begin{dcases}
		\sin \xi	& \xi \ge 0,\\
		0		& \xi < 0,
	\end{dcases}
\]
and consider the pseudomeasure $\hat{g}$. Next we consider a function $h \in S_0(\R)$ which is equal to $1$ on $[-1,1]$ and is supported on $[-3, 3]$. For definiteness, we take the trapezoid function $\frac12 \mathbf{1}_{[-2,2]}* \mathbf{1}_{[-1,1]}$. We then set
\[
	\nu(x) = \sum_{n=3}^{\infty} (h\hat{g})(x- 2\pi n^{3/2}).
\]

We now show
\begin{proposition} The above defined $\nu$ is a mild distribution in $S_0'(\R)\setminus SW(\R)$.
\end{proposition}
Clearly, $\nu$ defines an element of $S_0'(\R)$: if $\psi \in S_0(\R)$ then\footnote{See again \cite{Ja18} for an equivalent norm on $S_0(G)$ in terms of the sum of the $A$-norms of translates of a localization of $\psi$.}
\[
	\abs{\langle \nu, \psi\rangle} \le \sum_{n=3}^{\infty}\abs[\big]{\bigl\langle h(x-2\pi n^{3/2})\hat{g}(x-2\pi n^{3/2}), \psi(x)\bigr\rangle} \le \sum_{n=3}^{\infty}\norm{(T_{2\pi n^{3/2}}h) \psi}_{A(\R)} < \infty.
\]

On the other hand, we will show $\nu \notin SW'(\R)$ by testing it against the $m$th partial sums
\[
F_m(x):=\sum_{n=3}^{m}\frac{f_n(x-2\pi n^{3/2})}{n(\log n)^2}.
\]
We will show that $F_m \to f$ in the space $SW(\R)$, and so in particular the norms $\norm{F_m}_{SW(\R)}$ are uniformly bounded.

\begin{lemma}\label{SW-convergence}
We have $\| f-F_m \|_{SW(\R)} \ll 1/\log m$. In particular, $F_m \to f $ in $\| \cdot \|_{SW(\R)}$.
\end{lemma}
\begin{proof} The estimate is clear for $W$ in the $x$-variable, $\norm{f-F_m}_{W} \ll \sum_{n>m} c_n \ll 1/\log m$.

The same rate of convergence for the $W$-norm of the Fourier transform will follow from the following estimate:
\[
	\sum_{n > m}\frac{\e^{-2\pi\I n^{3/2}\xi}}{n(\log n)^2} \hat{f_n}(\xi)
\ll \begin{dcases}
		\frac{1}{\log m}												&\abs{\xi} \le 2, \\
		\frac{1}{\abs{\xi}^{5/6}m^{1/4}(\log m)^2} + \frac{1}{m(\log m)^2}			&2< \abs{\xi} \le m,\\
		\frac{1}{\abs{\xi}(\log \abs{\xi})^2}								&\abs{\xi} > m.
	\end{dcases}
\]
The $|\xi|\le 2$ case is obvious. For $2<\xi\le m$ we write $\hat{f_n}(\xi)=\sin(\xi) \left(\xi/n+O((\xi/n)^2) \right)$, and note that the contribution of the error term is at most $\ll \sum_{n>m} \frac{1}{n(\log n)^2} \frac{n}{\xi^2} \left(\frac{\xi}{n}\right)^2 = \sum_{n>m} \frac{1}{n^2(\log n)^2} \ll \frac{1}{m(\log m)^2}$, whereas the main term is $G_m(\xi) = \frac{\sin \xi}{\xi} \cdot O\left(\frac{\xi^{1/6}}{m^{1/4}(\log m)^2} \right)$ according to \eqref{partialsummation}. This furnishes the second case. Finally, for $m>\xi$ we use $\hat{f_n}(\xi)=\sin(\xi) \left(\xi/n+O((\xi/n)^3) \right)$ and argue as before for $G_\xi(\xi)$.
\end{proof}

Now by construction,
\[
	\biggl\langle \nu(x), \sum_{n=3}^{m}\frac{f_n(x-2\pi n^{3/2})}{n(\log n)^2} \biggr\rangle = \sum_{n=3}^{m} \frac{1}{n(\log n)^2}\int_{0}^{\infty} \hat{f_n}(\xi) \sin \xi \dif \xi.
\]
This latter integral equals
\[
	\int_0^{\infty}\frac{2n}{\xi^2}\sin\biggl(\frac{2n-1}{2n}\xi\biggr)\sin\biggl(\frac{\xi}{2n}\biggr)\sin \xi\dif \xi = \int_1^{n} \frac{\sin^2 \xi}{\xi} \dif \xi + O(1) \asymp \log n.
\]
Inserting this estimate yields
\[
	\biggl\langle \nu(x), \sum_{n=3}^{m}\frac{f_n(x-2\pi n^{3/2})}{n(\log n)^2} \biggr\rangle \asymp \sum_{n=3}^{m}\frac{1}{n\log n} \asymp \log\log m.	
\]
In particular, $\nu$ is unbounded on a sequence of functions in $S_0(\R)$ with bounded $SW$-norm, and hence cannot be in $SW'(\R)$.

\end{document}